\documentclass[12pt]{amsart}
\usepackage[utf8]{inputenc}
\usepackage[T1]{fontenc}
\usepackage{mathptmx}
\usepackage{amsmath,amssymb,amsthm,mathrsfs}
\usepackage[margin=1in]{geometry}
\usepackage{booktabs,enumitem}
\usepackage[pagewise]{lineno}
\usepackage[dvipsnames]{xcolor}
\usepackage[colorlinks=true,linkcolor=blue!50!black,citecolor=blue!50!black,urlcolor=blue!50!black]{hyperref}
\usepackage{microtype}
\allowdisplaybreaks

\numberwithin{equation}{section}
\theoremstyle{plain}
\newtheorem{theorem}{Theorem}[section]
\newtheorem{lemma}[theorem]{Lemma}
\newtheorem{proposition}[theorem]{Proposition}
\newtheorem{corollary}[theorem]{Corollary}
\theoremstyle{definition}
\newtheorem{definition}[theorem]{Definition}
\newtheorem{assumption}[theorem]{Assumption}
\newtheorem{problem}{Open problem}
\theoremstyle{remark}
\newtheorem{remark}[theorem]{Remark}

\newcommand{\R}{\mathbb{R}}
\newcommand{\C}{\mathbb{C}}
\newcommand{\T}{\mathbb{T}}
\newcommand{\E}{\mathbb{E}}
\newcommand{\Pb}{\mathbb{P}}
\newcommand{\Hil}{\mathcal{H}}
\newcommand{\ii}{\sqrt{-1}}
\newcommand{\dd}{\,\mathrm{d}}
\newcommand{\Ric}{\operatorname{Ric}}
\newcommand{\Rm}{\operatorname{Rm}}
\newcommand{\tr}{\operatorname{tr}}
\newcommand{\dom}{\operatorname{dom}}
\newcommand{\Len}{\operatorname{Len}}
\newcommand{\Vol}{\operatorname{Vol}}
\newcommand{\Id}{\mathrm{Id}}
\newcommand{\Lip}{\operatorname{Lip}}
\newcommand{\cdom}{\overline{\dom\Phi}}
\newcommand{\pd}{\partial}
\newcommand{\dbar}{\bar\partial}
\newcommand{\eps}{\varepsilon}
\newcommand{\norm}[1]{\lVert #1\rVert}
\newcommand{\ip}[2]{\langle #1,#2\rangle}
\newcommand{\nsp}{\mathsf V}
\newcommand{\vz}{\mathrm{Vol}_0}
\newcommand{\hpf}{\mathsf S}
\newcommand{\rd}{\mathfrak l}

\begin{document}

\title[Stochastic analysis and control of geometric evolutions]{Stochastic analysis and control of geometric evolutions}

\author{Sivaguru S. Sritharan}
\address{Go.AI, Inc.}
\email{provostsritharan@gmail.com}



\begin{abstract}
Many geometric structures are constructed by heat flows. We study such flows as infinite-dimensional control systems and ask whether optimal controls exist, how value functions behave, how the flows respond to noise, and whether the geometry can be estimated from noisy observations. Our first main result concerns subdifferential evolutions with bounded flux: the Itô map of the additively forced equation is continuous with an explicit modulus. This yields a Freidlin--Wentzell large deviation principle and an $O(\eps^{1/4})$ small-noise estimate for value functions. The graph curve shortening flow is of this type, with flux bounded by $\pi/2$. Secondly, Cao's parabolic complex Monge--Ampère flow is the Bellman equation of a stochastic control problem whose optimal state is Brownian motion of the time-reversed Kähler--Ricci flow, and Calabi--Yau and Kähler--Einstein potentials are the ergodic and discounted value functions. Thirdly, the Ricci flow with homothetic noise is a random time change of the deterministic flow, also through surgery. This gives explicit extinction probabilities, a rate for early extinction, and a filter for a two-dimensional hypoelliptic signal. We also show that Perelman's reduced length is the value function of a regular Bolza problem and that his reduced density satisfies a Feynman--Kac inequality. Controlled Hodge, harmonic map and Hermitian Yang--Mills flows are treated by related methods. The Hamilton--Perelman theorems are used as inputs and are not reproved.
\end{abstract}

\maketitle

\setcounter{tocdepth}{1}
\tableofcontents

\section{Introduction}\label{sec:intro}

\subsection{Geometric evolutions as dynamical systems}
Many of the central nonlinear equations of global differential geometry are elliptic: the harmonic map equation, the Hermitian Yang--Mills equation, the complex Monge--Ampère equation of Calabi and Yau, and the Einstein equation. As Jost emphasises \cite{jost}, they are often solved parabolically: one deforms an initial object along the negative gradient of a natural energy and proves that the flow exists for all time and converges. The harmonic map heat flow of Eells and Sampson \cite{eells-sampson}, the Hermitian Yang--Mills flow of Donaldson \cite{donaldson85}, the Kähler--Ricci flow of Cao \cite{cao85} and the Ricci flow of Hamilton \cite{hamilton82} are all of this kind, and so, for plane curves, is the curve shortening flow of Gage--Hamilton and Grayson \cite{gage-hamilton,grayson}. Perelman's completion of Hamilton's programme \cite{perelman1,perelman2,perelman3}, expounded in detail in \cite{cao-zhu,kleiner-lott08,morgan-tian}, proved Thurston's geometrization conjecture \cite{thurston} and with it the Poincaré conjecture.

A geometric heat flow is a dynamical system on an infinite-dimensional state space: a space of curves, maps, Hermitian metrics, Kähler potentials or Riemannian metrics. It is therefore natural to ask of it the questions that control theory and stochastic analysis ask of any dynamical system:
\begin{enumerate}[label=(Q\arabic*),leftmargin=3em]
\item Can the flow be steered, and does an optimal steering exist?
\item What is the structure of the value function? Is it the (viscosity) solution of an infinite-dimensional Hamilton--Jacobi--Bellman (HJB) equation?
\item How does the flow behave under random perturbation: well-posedness, long-time behaviour, small-noise large deviations?
\item Can the geometric state be estimated from noisy, partial observations (nonlinear filtering)?
\end{enumerate}
For the Navier--Stokes equations these four questions have been studied through dynamic programming and the HJB equation \cite{sritharan91}, control with monotone viscosities \cite{sritharan00}, flow-invariance feedback \cite{barbu-sritharan01}, well-posedness of the stochastic equations by local monotonicity \cite{menaldi-sritharan}, large deviations \cite{sritharan-sundar,manna-sritharan-sundar}, and nonlinear filtering of stochastic Navier--Stokes and related dynamics \cite{sritharan96,fernando-sritharan,sritharan-mudaliar23,sritharan-mudaliar25}. This paper carries the same four questions over to geometric evolutions.

\subsection{The guiding structural observation}
The analytic engine behind \cite{sritharan00,menaldi-sritharan,sritharan-sundar} is monotonicity, global or local: the nonlinearity is dissipative in a Hilbert norm, possibly up to a localising weight. It gives uniqueness and stability, passage to the limit along minimising sequences, and the Lipschitz continuity of value functions on which the viscosity theory of Crandall--Lions and Tataru rests \cite{crandall-lions-vi,tataru}. Under an additional condition it also gives continuity of Itô maps, from which large deviations follow. Each geometric flow considered here has a monotone, contractive or convex structure of this kind, although often not the obvious one. Table~\ref{tab:structures} lists them.

\begin{table}[ht]
\centering
\small
\renewcommand{\arraystretch}{1.15}
\caption{Monotone, contractive or convex structures of the geometric evolutions treated in this paper.}\label{tab:structures}
\begin{tabular}{@{}p{0.27\textwidth}p{0.55\textwidth}l@{}}
\toprule
Flow & Contractive or convex structure & Section\\
\midrule
Hodge heat flow & linear, self-adjoint; kernel $=\Hil^k\cong H^k_{\mathrm{dR}}(M)$ & \S\ref{sec:hodge}\\
Graph curve shortening & $L^2$-gradient of a convex $\Phi$ of linear growth; flux $\le\pi/2$ & \S\ref{sec:csf}\\
Harmonic map flow, $K_N\le0$ & Hartman: $d(u_1,u_2)$ is a subsolution & \S\ref{sec:hm}\\
Hermitian Yang--Mills flow & Donaldson's distance is a subsolution; scalar directions decouple & \S\ref{sec:hym}\\
Kähler--Ricci flow & concavity of $\log\det$ $\Rightarrow$ Bellman equation & \S\ref{sec:kr}\\
Ricci flow on surfaces & $\dot H^{-1}$-gradient of the Boltzmann entropy & \S\ref{sec:ricci}\\
Ricci flow, all dimensions & scale invariance of $\Ric$ $\Rightarrow$ homothetic decoupling & \S\ref{sec:ricci}\\
Perelman's $\mathcal L$-geometry & value function of a regular Bolza problem & \S\ref{sec:ricci}\\
\bottomrule
\end{tabular}
\end{table}

\subsection{Relation to geometric mechanics and control}
Several results below belong to classical Hamilton--Jacobi theory. After the change of variable $s=\sqrt\tau$, Perelman's $\mathcal L$-length is the action of a time-dependent mechanical Lagrangian with kinetic energy $\frac12|\beta|^2_{g(s^2)}$ and potential $-2s^2R$. The reduced length is Hamilton's principal function of this Lagrangian and solves the Hamilton--Jacobi equation \eqref{eq:HJW}. In the Bellman equation of the Kähler--Ricci flow the controlled quantity is the diffusion matrix, and the optimal feedback is the inverse of the evolving Kähler metric. The gradient structure of the Ricci flow gives a dissipation identity in the sense of systems theory (Remark~\ref{rem:passivity}), and Perelman's surgery can be written as an impulse control of a hybrid system (\S\ref{sec:impulse}).

\subsection{Main results}
The principal contributions are the bounded-flux theory and its application to curve shortening (I, III), the Bellman representation of the Kähler--Ricci flow (VI), and the analysis of the Ricci flow with homothetic noise together with the Feynman--Kac inequality for Perelman's reduced density (VII). Items (II), (IV) and (V) are shorter and show how the same questions are answered for the other flows. To our knowledge the results listed are new, except where a classical source is named.
\begin{enumerate}[label=(\Roman*),leftmargin=2.6em]
\item \emph{Abstract framework (\S\ref{sec:abstract}).} For controlled evolutions $y'+\pd\Phi(y)\ni B\alpha$ with $\Phi$ convex, lower semicontinuous and with compact sublevel sets, we prove existence of optimal controls and Lipschitz continuity of the value function together with the dynamic programming principle (Theorems~\ref{thm:exist}, \ref{thm:dpp}). Under a bounded-flux condition we prove a locally $\frac12$-Hölder estimate for the Itô map of the additively forced equation which depends on the monotone operator only through its flux constant (Theorem~\ref{thm:ito}), and we identify the equation solved by the resulting limit solutions (Proposition~\ref{prop:limit}). A small-noise large deviation principle (Theorem~\ref{thm:ldp}) and the estimate $|V^\eps-V|\le C\eps^{1/4}$ for value functions (Proposition~\ref{prop:smallnoise}) follow.
\item \emph{Hodge heat flow (\S\ref{sec:hodge}).} For the stochastic Hodge heat flow on $k$-forms with observations and noise adapted to the Hodge decomposition, the Kalman filter error covariance on the harmonic forms is $(P_0^{-1}+tC_{\Hil}^*C_{\Hil})^{-1}$ when the harmonic forms are not excited by noise; its limit has rank $\dim\ker C_{\Hil}\le b_k(M)$, and the error on the remaining harmonic modes decays only like $t^{-1}$ (Theorem~\ref{thm:hodge}).
\item \emph{Curve shortening (\S\ref{sec:csf}).} The graph curve shortening flow $u_t=(\arctan u_x)_x$ satisfies all hypotheses of (I), including bounded flux with constant $\pi/2$. We obtain optimal controls, Lipschitz value functions, viscosity solvability of the HJB equation, a pathwise solution theory for additive noise and a Freidlin--Wentzell large deviation principle (Theorems~\ref{thm:csf-oc}--\ref{thm:csf-ldp}). For convex closed curves, an isoperimetric feedback interpolates between curve shortening and Gage's area-preserving flow (Proposition~\ref{prop:iso}).
\item \emph{Harmonic map heat flow (\S\ref{sec:hm}).} We prove a controlled Eells--Sampson theorem for feedback fields on the target, existence of optimal feedbacks in Hölder-bounded classes, and a controlled Hartman contraction (Theorems~\ref{thm:ces}, \ref{thm:hm-opt}, Proposition~\ref{prop:hartman}).
\item \emph{Hermitian Yang--Mills flow (\S\ref{sec:hym}).} Central (scalar) controls and central space--time noise decouple: $H=e^fK$, where $K$ solves Donaldson's flow and $f$ a scalar (stochastic) heat equation (Theorem~\ref{thm:hym}).
\item \emph{Kähler--Ricci flow as a Bellman equation (\S\ref{sec:kr}).} Using the identity \[\log\det M=\min_{B>0}\{\tr(BM)-\log\det B-n\},\] a matrix form of the Gaveau--Krylov representation, we prove that Cao's parabolic complex Monge--Ampère flow is the HJB equation of a stochastic control problem with entropic running cost, whose optimal state process is Brownian motion of the time-reversed (twisted) Kähler--Ricci flow (Theorem~\ref{thm:cao}). Yau's Calabi--Yau potential solves an ergodic Bellman equation with ergodic constant $\log(\vz/\int\Omega)$ (Theorem~\ref{thm:cy}), where $\vz=\int\omega_0^n$, and the Aubin--Yau Kähler--Einstein potential is a discounted value function, which gives a probabilistic proof of its uniqueness (Theorem~\ref{thm:ke}).
\item \emph{Ricci flow and the Hamilton--Perelman programme (\S\ref{sec:ricci}).}
\begin{enumerate}[label=(\alph*)]
\item In the variable $s=\sqrt\tau$, Perelman's reduced length is the value function of a regular Bolza problem. It is the viscosity solution of $\pd_\tau L+|\nabla L|^2/(4\sqrt\tau)=\sqrt\tau R$ and is locally semiconcave (Theorem~\ref{thm:lvisc}). Perelman's reduced density satisfies a Feynman--Kac inequality along Brownian motion of the evolving metric, and the monotonicity of the reduced volume follows (Theorem~\ref{thm:density}).
\item On surfaces, the classical $\dot H^{-1}$-gradient structure of the logarithmic fast-diffusion equation gives an $\dot H^{-1}$-contraction for the Ricci flow that persists under area-neutral conformal controls (Proposition~\ref{prop:surf}).
\item In any dimension, the Stratonovich Ricci flow with homothetic noise $\dd g=-2\Ric(g)\dd t+g\circ\dd\xi_t$ is solved by $g_t=e^{\xi_t}\tilde g(\theta_t)$ with $\theta_t=\int_0^te^{-\xi_s}\dd s$, also through Perelman's surgeries (Theorem~\ref{thm:homothetic}). Consequences on closed simply connected $3$-manifolds: almost-sure extinction when the Stratonovich drift is nonpositive; the extinction probability $\gamma(\nu,2/(\sigma^2T^*))/\Gamma(\nu)$ when it is positive (Theorem~\ref{thm:extinct}); a Freidlin--Wentzell rate for early extinction (Theorem~\ref{thm:ldp-ext}); and a Zakai filter for the two-dimensional hypoelliptic signal that determines the geometry (Theorem~\ref{thm:ricci-filter}).
\item Perelman's surgery is formulated as an impulse control and the Colding--Minicozzi width as a finite-time Lyapunov function (\S\ref{sec:impulse}).
\end{enumerate}
\end{enumerate}

\subsection{What this paper does not claim}
No new proof of the Poincaré conjecture is given. In \S\ref{sec:ricci} the Hamilton--Perelman theorems (canonical neighbourhoods, finitely many surgeries on finite intervals, finite extinction for simply connected manifolds) are inputs, taken from \cite{perelman2,perelman3,cao-zhu,morgan-tian,kleiner-lott08,colding-minicozzi}. What is new is the control-theoretic and stochastic structure built on them. Likewise, for stochastic curve shortening we rely on the ergodic results of Es-Sarhir, von Renesse and Stannat \cite{es-sarhir-vr,es-sarhir-vrs}, which give polynomial rather than exponential stability. We do not assert exponential mixing, ergodic control or filter stability rates that the present state of the art does not support. These are formulated as open problems in \S\ref{sec:filter}.

\emph{Companion work.} The verification argument used in \S\S\ref{sec:kr} and~\ref{sec:ricci} is developed abstractly, on Lie groups, Hilbert spaces, spaces of measures and state spaces of $C^*$-algebras, in \cite{sritharan-hj}. Optimal control, filtering and large deviations for Yang--Mills and other gauge fields, which complement the Hermitian Yang--Mills results of \S\ref{sec:hym}, are treated in \cite{sritharan-gauge}. No result of the present paper depends on either.

\subsection{Conventions}
A statement whose heading carries a citation and which is not followed by a proof is quoted from the literature. A statement followed by a proof outline is obtained by applying a cited general theorem, and the outline verifies its hypotheses. Every other statement is proved in full.

$H$ denotes a real separable Hilbert space with inner product $\ip\cdot\cdot$. $(\Omega,\mathcal F,(\mathcal F_t),\Pb)$ is a filtered probability space satisfying the usual conditions, and $W$ is a cylindrical or $Q$-Wiener process. On a Riemannian manifold, $\Delta$ is the (negative semidefinite) Laplace--Beltrami operator. By the Brownian motion of a metric $g$ we mean the diffusion with generator $\Delta_g$ (twice the probabilists' normalisation). For a family $g(t)$ the generator at time $t$ is $\Delta_{g(t)}$. On a Kähler manifold we write $\omega=\ii\, g_{j\bar k}\dd z^j\wedge\dd\bar z^k$, so that $\omega_\varphi=\omega_0+\ii\pd\dbar\varphi$ has components $g_{j\bar k}+\varphi_{j\bar k}$. Constants $C$ may change from line to line.

Some letters are reserved. $V$ and $V^\eps$ are value functions, $\nsp$ is the Hilbert space in which the noise takes its values, and $\vz$ is the volume of the reference Kähler form. $\ell$ is a running cost, and $\rd$ is Perelman's reduced distance. $\tau(u)$ is the tension field of a map, $\tau$ is reversed time in Perelman's theory, and $\theta_t$ is the random clock of \S\ref{sec:homothetic}.

\subsection{Organisation}
Section~\ref{sec:history} places the paper in its historical context. Section~\ref{sec:abstract} sets up the abstract framework. Sections~\ref{sec:hodge}--\ref{sec:kr} treat, in order, the Hodge heat flow, curve shortening, harmonic maps, the Hermitian Yang--Mills flow and the Kähler--Ricci flow. Section~\ref{sec:ricci} treats the Ricci flow and the Hamilton--Perelman programme. Section~\ref{sec:filter} treats nonlinear filtering across the models, collects open problems and concludes.

\section{Historical and conceptual background}\label{sec:history}
This section recalls the origin of the ideas used later. It is not a survey. Questions (Q1)--(Q3) have each been asked, in some form, of at least one geometric flow. For (Q4) we know of no earlier work on geometric flows, and \S\ref{sec:nlf} recalls the general tools.

\subsection{Heat flows in geometry}
The curve shortening flow was proposed by Mullins in 1956 as a model for the motion of grain boundaries in annealed metals \cite{mullins}. Its higher-dimensional analogue, the mean curvature flow, was studied by Brakke in the setting of varifolds \cite{brakke} and by Huisken for convex hypersurfaces \cite{huisken}. Gage and Hamilton proved that convex plane curves shrink to round points \cite{gage-hamilton}, and Grayson that embedded curves become convex before they collapse \cite{grayson}. Gage also introduced an area-preserving variant that converges to a circle \cite{gage86}, which reappears in \S\ref{sec:iso} as the high-gain limit of a feedback law.

In 1964 Eells and Sampson \cite{eells-sampson} introduced the harmonic map heat flow. For targets of nonpositive sectional curvature they proved global existence and convergence to a harmonic map homotopic to the initial one, by maximum-principle estimates based on the Bochner formula. Hartman \cite{hartman} added uniqueness within homotopy classes. Jost's monograph \cite{jost} gives a unified parabolic treatment of harmonic maps, Hermitian Yang--Mills connections and the Calabi conjecture, and we follow its organisation in \S\S\ref{sec:hm}--\ref{sec:kr}.

In complex geometry, Donaldson introduced a heat flow for Hermitian metrics on holomorphic bundles and used it to prove that stable bundles over curves \cite{donaldson83} and over projective algebraic surfaces \cite{donaldson85} carry Hermitian--Einstein metrics. Uhlenbeck and Yau \cite{uhlenbeck-yau} established the Kobayashi--Hitchin correspondence on compact Kähler manifolds, and Simpson \cite{simpson} gave a heat-flow proof in a general setting that includes Higgs bundles. Calabi asked in the 1950s whether every form representing the first Chern class is the Ricci form of a Kähler metric \cite{calabi}. Yau \cite{yau} answered this by solving the complex Monge--Ampère equation, and Aubin \cite{aubin} and Yau independently constructed Kähler--Einstein metrics when $c_1<0$. Cao \cite{cao85} reproved both results parabolically by means of what is now called the Kähler--Ricci flow.

Hamilton introduced the Ricci flow in 1982 \cite{hamilton82} and proved that a closed $3$-manifold with positive Ricci curvature is diffeomorphic to a spherical space form. DeTurck \cite{deturck} simplified the short-time existence theory. Perelman's analysis of singularities in 2002--2003 \cite{perelman1,perelman2,perelman3} introduced the entropy functionals, the reduced length and reduced volume, canonical neighbourhoods and a controlled surgery procedure. Besides the expositions already cited, Topping's lectures \cite{topping} are an introduction. A canonical Ricci flow through singularities in dimension three, obtained as a limit of flows with surgery, was constructed by Kleiner and Lott \cite{kleiner-lott17}, and its uniqueness was proved by Bamler and Kleiner \cite{bamler-kleiner}.

\subsection{Gradient flows and monotone operators}
The functional-analytic theory of gradient flows of convex functionals predates most of these flows. The work of Minty \cite{minty} on monotone operators, Kōmura's generation theorem \cite{komura} and Brezis's monograph \cite{brezis73} established that the subdifferential of a convex lower semicontinuous functional on a Hilbert space generates a contraction semigroup, and that the associated evolution equation has strong solutions with regularising effects. Crandall and Liggett \cite{crandall-liggett} extended the generation theory to accretive operators on Banach spaces. Gradient flows in metric spaces \cite{ags}, together with the Wasserstein interpretation of diffusion equations by Jordan, Kinderlehrer and Otto \cite{jko,otto}, showed that a suitable metric can turn an apparently non-convex flow into a convex one. Sections~\ref{sec:csf} and \ref{sec:ricci} use this observation. The graph curve shortening flow is the $L^2$-gradient flow of a convex functional other than length, and the Ricci flow on surfaces is the $\dot H^{-1}$-gradient flow of an entropy, an instance of Brezis's $H^{-1}$ theory of filtration equations \cite{brezis71}.

\subsection{Dynamic programming and viscosity solutions}
Bellman's principle of optimality \cite{bellman} reduces an optimal control problem to a first- or second-order Hamilton--Jacobi--Bellman equation for the value function. The weak theory of such equations is that of viscosity solutions, introduced by Crandall and Lions \cite{crandall-lions83} and surveyed in \cite{cil,fleming-soner}. For evolution equations in Hilbert space the HJB equation contains an unbounded operator, which is nonlinear when the dynamics are. Crandall and Lions developed a series of infinite-dimensional theories for this setting, and Tataru \cite{tataru}, together with Crandall and Lions \cite{crandall-lions-vi}, treated equations driven by nonlinear $m$-accretive operators, a class that contains the gradient flows above. Conforti, Kraaij and Tonon \cite{ckt} recently proved a comparison principle for controlled gradient flows in metric spaces. The monograph of Fabbri, Gozzi and Święch \cite{fgs} gives a comprehensive account. For fluid dynamics the dynamic programming approach was initiated in \cite{sritharan91}, and the corresponding monotone-operator methods were developed in \cite{sritharan00,menaldi-sritharan}.

\subsection{Earlier encounters between control and geometric evolution}
Three earlier lines of work connect control theory with geometric evolution.

Osher and Sethian \cite{osher-sethian} proposed to represent an evolving hypersurface as a level set of a function solving a degenerate parabolic equation. Evans and Spruck \cite{evans-spruck} and Chen, Giga and Goto \cite{cgg} independently developed the viscosity-solution theory of this equation, which defines mean curvature flow through singularities.

Geometric flows have also been represented by stochastic target problems and games. Soner and Touzi \cite{soner-touzi} showed that mean curvature flow is the reachability set of a stochastic target problem, so that the evolving surface is described by a dynamic programming principle. Kohn and Serfaty \cite{kohn-serfaty} gave a deterministic two-person game whose value function converges to the level-set solution of motion by curvature. Closest to the present paper, Neel and Popescu \cite{neel-popescu} represented the Ricci flow on compact surfaces by a stochastic target problem and used couplings of the resulting processes to prove convergence of the normalised flow for nonpositive Euler characteristic. Their representation concerns the conformal factor on a surface. Theorem~\ref{thm:cao} concerns the potential of the Kähler--Ricci flow in every dimension, and it is a standard control problem with a running cost rather than a target problem.

The third line is the stochastic-control treatment of Monge--Ampère equations. Gaveau \cite{gaveau} represented solutions of complex Monge--Ampère equations on pseudoconvex domains as value functions of control problems in which the controller chooses the diffusion matrix, and Krylov \cite{krylov} developed the general theory of concave fully nonlinear equations by means of such representations. Section~\ref{sec:kr} adapts this idea to compact Kähler manifolds with an entropic running cost. The concavity of $\log\det$ supplies the Bellman structure.

\subsection{Stochastic analysis on manifolds and geometric flows}
Brownian motion on a Riemannian manifold was constructed by Itô \cite{ito50} through stochastic differential equations on manifolds, and the theory is developed in the books of Elworthy \cite{elworthy} and of Ikeda and Watanabe \cite{ikeda-watanabe}. Brownian motion with respect to a time-dependent family of metrics was constructed by Arnaudon, Coulibaly and Thalmaier \cite{act}, with applications to the Ricci flow. Haslhofer and Naber \cite{haslhofer-naber} characterised solutions of the Ricci flow by martingale estimates on path space, and McCann and Topping \cite{mccann-topping}, Topping \cite{topping09} and Lott \cite{lott09} related the Ricci flow and Perelman's reduced volume to optimal transport. Theorem~\ref{thm:density} gives a Feynman--Kac counterpart of the monotonicity of the reduced volume.

Stochastic geometric flows have also been studied directly. Funaki \cite{funaki} constructed a stochastic harmonic map flow from the circle; Es-Sarhir and von Renesse \cite{es-sarhir-vr} and Es-Sarhir, von Renesse and Stannat \cite{es-sarhir-vrs} constructed and studied stochastic curve shortening; Hocquet \cite{hocquet} showed that noise can produce finite-time singularities of the harmonic map flow from surfaces; and Dubédat and Shen \cite{dubedat-shen} constructed a renormalised stochastic Ricci flow on surfaces. The large deviation theory of Freidlin and Wentzell \cite{freidlin-wentzell,dembo-zeitouni} provides the small-noise asymptotics, and the weak convergence method of Budhiraja and Dupuis \cite{budhiraja-dupuis} is the usual route for stochastic PDEs whose solution map is not continuous in the noise. Section~\ref{sec:abstract} shows that, under a bounded-flux condition, the solution map is continuous in the noise, so that the classical contraction principle applies directly.

\subsection{Nonlinear filtering}\label{sec:nlf}
The filtering problem asks for the conditional law of a hidden signal given noisy observations. For linear Gaussian systems the answer is the Kalman--Bucy filter, whose infinite-dimensional theory is developed in \cite{bdfm,curtain-zwart}. For nonlinear Markov signals the unnormalised conditional law satisfies the Zakai equation; uniqueness of its measure-valued solutions goes back to Szpirglas \cite{szpirglas} and, through the filtered martingale problem, to Kurtz and Ocone \cite{kurtz-ocone} (see \cite{bain-crisan}). Hypoelliptic signals lead to filters with smooth conditional densities by the partial Malliavin calculus of Kusuoka and Stroock \cite{kusuoka-stroock}. Section~\ref{sec:filter} applies these tools to stochastic curve shortening and to the homothetic stochastic Ricci flow.

\section{An abstract framework: subdifferential evolutions under control and noise}\label{sec:abstract}
Several flows below are gradient flows of convex functionals in a suitable Hilbert space: curve shortening in graph form, the Ricci flow on surfaces in conformal form, and the linear Hodge flow. We first develop the control and stochastic theory at this level of generality. The structure parallels the treatment of the Navier--Stokes equations with monotone viscosities in \cite{sritharan00} and the local-monotonicity method of \cite{menaldi-sritharan}. The new ingredient is the bounded-flux condition of \S\ref{sec:flux}, which makes the Itô map continuous.

\subsection{Setting}
Let $H$ and $U$ be real separable Hilbert spaces and $B\in\mathcal L(U,H)$. Let $\Phi:H\to[0,\infty]$ be proper, convex and lower semicontinuous, with subdifferential $\pd\Phi$. This is a maximal monotone operator on $H$ \cite[Ch.~II]{brezis73}.

\begin{assumption}[Compactness]\label{ass:compact}
For every $c>0$ the set $\{y\in H:\Phi(y)\le c,\ \norm y\le c\}$ is compact in $H$.
\end{assumption}

The controlled state equation is
\begin{equation}\label{eq:state}
y'(t)+\pd\Phi(y(t))\ni B\alpha(t)+f(t),\quad t\in(0,T),\qquad y(0)=y_0,
\end{equation}
with $\alpha\in L^2(0,T;U)$ and $f\in L^2(0,T;H)$. A \emph{strong solution} is a $y\in W^{1,2}(0,T;H)$ with $y(t)\in\dom\pd\Phi$ for a.e.\ $t$, together with a selection $\eta(t)\in\pd\Phi(y(t))$, such that $y'+\eta=B\alpha+f$ a.e.

\begin{lemma}[Brezis]\label{lem:brezis}
Let $y_0\in\dom\Phi$ and $g:=B\alpha+f\in L^2(0,T;H)$. Then \eqref{eq:state} has a unique strong solution, $t\mapsto\Phi(y(t))$ is absolutely continuous, and
\begin{equation}\label{eq:energy}
\frac12\int_0^t\norm{y'(s)}^2\dd s+\Phi(y(t))\le\Phi(y_0)+\frac12\int_0^t\norm{g(s)}^2\dd s,\qquad t\in[0,T].
\end{equation}
If $y_1,y_2$ are strong solutions with data $(y_{0,i},g_i)$, then
\begin{equation}\label{eq:contract}
\norm{y_1(t)-y_2(t)}\le\norm{y_{0,1}-y_{0,2}}+\int_0^t\norm{g_1(s)-g_2(s)}\dd s.
\end{equation}
\end{lemma}

\begin{proof}
Existence, uniqueness and absolute continuity of $\Phi(y(\cdot))$ are in \cite[Ch.~III]{brezis73}; see also \cite[Ch.~4]{barbu10}. For \eqref{eq:energy}, the chain rule $\frac{\dd}{\dd t}\Phi(y)=\ip{\eta}{y'}$ gives $\frac{\dd}{\dd t}\Phi(y)=\ip{g-y'}{y'}\le\frac12\norm g^2-\frac12\norm{y'}^2$; integrate. For \eqref{eq:contract}, monotonicity of $\pd\Phi$ gives $\frac12\frac{\dd}{\dd t}\norm{y_1-y_2}^2\le\ip{g_1-g_2}{y_1-y_2}$. Hence $\frac{\dd}{\dd t}(\norm{y_1-y_2}^2+\delta^2)^{1/2}\le\norm{g_1-g_2}$ for every $\delta>0$; integrate and let $\delta\downarrow0$.
\end{proof}

\subsection{Existence of optimal controls}
Let $K\subset U$ be nonempty, closed and convex, and $\mathcal U_K=\{\alpha\in L^2(0,T;U):\alpha(t)\in K\text{ a.e.}\}$. Consider the Bolza cost
\begin{equation}\label{eq:bolza}
J(y_0;\alpha)=\int_0^T\Big(\ell(y(t))+\frac12\norm{\alpha(t)}_U^2\Big)\dd t+\psi(y(T)),\qquad y=y^{y_0,\alpha},
\end{equation}
with $\ell,\psi:H\to\R$ continuous and bounded below.

\begin{theorem}[Existence of an optimal control]\label{thm:exist}
Let Assumption~\ref{ass:compact} hold, $f\in L^2(0,T;H)$ and $y_0\in\dom\Phi$. Then there exists $\alpha^*\in\mathcal U_K$ with $J(y_0;\alpha^*)=\inf_{\mathcal U_K}J(y_0;\cdot)$.
\end{theorem}

\begin{proof}
Let $m=\inf J$. It is finite, because $\ell,\psi$ are bounded below and every $\alpha\in\mathcal U_K$ has finite cost. Let $(\alpha_n)$ be a minimising sequence, with states $y_n$ and selections $\eta_n=B\alpha_n+f-y_n'$. Since $\ell$ and $\psi$ are bounded below, $\sup_n\norm{\alpha_n}_{L^2(U)}<\infty$. By \eqref{eq:energy}, $(y_n')$ is bounded in $L^2(0,T;H)$ and $\sup_{n,t}\Phi(y_n(t))\le c$. Hence $\norm{y_n(t)-y_n(s)}\le C|t-s|^{1/2}$ and $\sup_{n,t}\norm{y_n(t)}\le c'$. By Assumption~\ref{ass:compact}, all $y_n(t)$ lie in a fixed compact subset of $H$. The Arzelà--Ascoli theorem yields a subsequence (not relabelled) with $y_n\to y$ in $C([0,T];H)$, $y_n'\rightharpoonup y'$ in $L^2(0,T;H)$ and $\alpha_n\rightharpoonup\alpha^*$ in $L^2(0,T;U)$. Since $\mathcal U_K$ is convex and closed, it is weakly closed, so $\alpha^*\in\mathcal U_K$. Moreover $\eta_n\rightharpoonup\eta:=B\alpha^*+f-y'$ in $L^2(0,T;H)$.

The realisation $\mathcal A$ of $\pd\Phi$ in $L^2(0,T;H)$, defined by $\eta\in\mathcal Ay\iff\eta(t)\in\pd\Phi(y(t))$ a.e., is the subdifferential of the convex lower semicontinuous functional $y\mapsto\int_0^T\Phi(y(t))\dd t$. It is therefore maximal monotone, hence closed in the strong$\times$weak topology. Since $y_n\to y$ strongly and $\eta_n\rightharpoonup\eta$ weakly with $\eta_n\in\mathcal Ay_n$, we get $\eta\in\mathcal Ay$. Thus $y$ is the strong solution with control $\alpha^*$, and $y=y^{y_0,\alpha^*}$ by uniqueness.

Finally, $\ell$ is continuous and $y_n\to y$ uniformly with values in a compact set, so $\int_0^T\ell(y_n)\to\int_0^T\ell(y)$; also $\psi(y_n(T))\to\psi(y(T))$, and the $L^2$-norm is weakly lower semicontinuous. Hence $J(y_0;\alpha^*)\le\liminf J(y_0;\alpha_n)=m$.
\end{proof}

\begin{remark}\label{rem:closure}
For $y_0\in\cdom\setminus\dom\Phi$, Brezis's regularising effect gives a solution with $\sqrt t\,y'\in L^2(0,T;H)$ and $t\Phi(y(t))$ bounded, uniformly for $g$ in bounded subsets of $L^2(0,T;H)$ \cite[Ch.~III]{brezis73}. The proof above then gives compactness on $[\delta,T]$ for every $\delta>0$. Near $t=0$, equicontinuity follows from \eqref{eq:contract} by comparison with solutions started at points of $\dom\Phi$ close to $y_0$. Theorem~\ref{thm:exist} therefore extends to all $y_0\in\cdom$.
\end{remark}

\subsection{Dynamic programming and the HJB equation}
For $(t,x)\in[0,T]\times\cdom$ define the value function
\[
V(t,x)=\inf_{\alpha\in\mathcal U_K(t,T)}\Big\{\int_t^T\Big(\ell(y(s))+\frac12\norm{\alpha(s)}^2\Big)\dd s+\psi(y(T))\Big\},\qquad y(t)=x.
\]

\begin{theorem}[Lipschitz continuity and dynamic programming]\label{thm:dpp}
Assume that $\ell$ and $\psi$ are Lipschitz with constants $L_\ell$ and $L_\psi$. Then:
\begin{enumerate}[label=(\alph*)]
\item $|V(t,x)-V(t,z)|\le(L_\ell(T-t)+L_\psi)\norm{x-z}$ for all $x,z\in\cdom$;
\item for $t\le s\le T$, $V(t,x)=\inf_\alpha\big\{\int_t^s(\ell(y(r))+\frac12\norm{\alpha(r)}^2)\dd r+V(s,y(s))\big\}$;
\item suppose that $f\equiv0$, that $K$ is bounded with $r_K=\sup_{a\in K}\norm a$, and that $\ell,\psi$ are also bounded. Let $S(t)$ be the contraction semigroup on $\cdom$ generated by $-\pd\Phi$. Then, for all $x\in\cdom$ and $0\le t\le s\le T$,
\begin{equation}\label{eq:modulus}
\big|V(t,x)-V(s,S(s-t)x)\big|\le(s-t)\Big[\sup|\ell|+\frac12r_K^2+(L_\ell T+L_\psi)\norm B\,r_K\Big].
\end{equation}
In particular $V$ is continuous on $[0,T]\times\cdom$.
\end{enumerate}
\end{theorem}

\begin{proof}
(a) For a fixed control, \eqref{eq:contract} gives $\norm{y^x(s)-y^z(s)}\le\norm{x-z}$, so the two costs differ by at most $(L_\ell(T-t)+L_\psi)\norm{x-z}$. Take the infimum over $\alpha$.

(b) The proof is the standard one \cite[Chs.~I--II]{fleming-soner}. It uses only two facts: concatenating admissible controls at time $s$ gives an admissible control, and \eqref{eq:state} has the flow property, which holds by uniqueness in Lemma~\ref{lem:brezis}.

(c) By \eqref{eq:contract}, which extends to initial data in $\cdom$ by density, a trajectory with $y(t)=x$ and control $\alpha\in\mathcal U_K$ satisfies $\norm{y(s)-S(s-t)x}\le\int_t^s\norm{B\alpha}\dd r\le(s-t)\norm B\,r_K$. By (a), $V(s,y(s))$ and $V(s,S(s-t)x)$ differ by at most $(L_\ell T+L_\psi)\norm B\,r_K(s-t)$. The running cost over $[t,s]$ is at most $(s-t)(\sup|\ell|+\frac12r_K^2)$ in absolute value. Inserting both bounds in (b) gives \eqref{eq:modulus}. For $t\le s$ and $x,z\in\cdom$, (a) and \eqref{eq:modulus} give
\[
|V(t,x)-V(s,z)|\le C(s-t)+(L_\ell T+L_\psi)\norm{S(s-t)x-z}.
\]
Since $S$ is strongly continuous and contractive, the right side tends to zero as $s-t\to0$ and $z\to x$ with $x$ or $z$ fixed, which is continuity.
\end{proof}

The estimate \eqref{eq:modulus} controls the time dependence of $V$ along the uncontrolled semigroup. It cannot be replaced by uniform continuity in $t$ on bounded sets of $x$, because $\norm{S(h)x-x}$ does not tend to zero uniformly on bounded sets. Remark~\ref{rem:nonuniform} gives an example for curve shortening.

With the Hamiltonian $\mathcal H(x,p)=\ell(x)+\min_{a\in K}\{\ip{Ba}{p}+\frac12\norm a^2\}$, the formal HJB equation reads
\begin{equation}\label{eq:hjb}
\pd_tV-\ip{\pd\Phi(x)}{DV}+\ip{f(t)}{DV}+\mathcal H(x,DV)=0,\qquad V(T,\cdot)=\psi.
\end{equation}
The term $\ip{\pd\Phi(x)}{DV}$ is unbounded and nonlinear. The viscosity theory for HJB equations driven by $m$-accretive nonlinear operators, due to Tataru \cite{tataru} and refined by Crandall and Lions \cite{crandall-lions-vi}, is suited to \eqref{eq:hjb}: test functions are paired with the semiflow generated by $-\pd\Phi$ rather than with $\pd\Phi$ itself.

\begin{proposition}[Viscosity characterisation; Tataru \cite{tataru}, Crandall--Lions \cite{crandall-lions-vi}]\label{prop:visc}
Let $0\in\pd\Phi(0)$, let $K$ be bounded, let $\ell,\psi$ be bounded and Lipschitz, and let $f\equiv0$. Then $V$ is a viscosity solution of \eqref{eq:hjb} in the sense of Tataru and Crandall--Lions. It is the unique such solution in the class of bounded functions $v$ on $[0,T]\times\cdom$ with $v(T,\cdot)=\psi$ such that $v(t,\cdot)$ is uniformly continuous, uniformly in $t$, and
\begin{equation}\label{eq:class}
\lim_{h\downarrow0}\ \sup_{0\le t\le T-h}\ \sup_{\norm x\le r}\big|v(t,x)-v(t+h,S(h)x)\big|=0\qquad\text{for every }r>0.
\end{equation}
\end{proposition}

\begin{proof}[Proof outline]
The Hamiltonian $\mathcal H$ is Lipschitz in $p$, with constant $\norm B\sup_K\norm a$, and Lipschitz in $x$; the operator $\pd\Phi$ is maximal monotone, that is, $m$-accretive, on $H$. These are the structural hypotheses of \cite{crandall-lions-vi}; see also \cite{tataru}. The sub- and supersolution inequalities follow from Theorem~\ref{thm:dpp}(b) in the usual way \cite[Ch.~II]{fleming-soner}, using the semiflow of $-\pd\Phi$ in place of a linear semigroup. Theorem~\ref{thm:dpp}(a) and \eqref{eq:modulus} show that $V$ belongs to the stated class. Uniqueness is the comparison theorem of \cite{tataru}, after the time reversal $t\mapsto T-t$. There, too, the data are attained along the semigroup, as in \eqref{eq:class} with $t+h=T$. See also \cite{crandall-lions-vi}, and \cite{ckt} for a recent comparison principle for controlled gradient flows.
\end{proof}

\subsection{Additive noise: a bounded-flux estimate and the Itô map}\label{sec:flux}
In \cite{sritharan-sundar,manna-sritharan-sundar}, large deviations were obtained by the weak convergence method of Budhiraja and Dupuis \cite{budhiraja-dupuis}, because the solution map is not continuous in the noise. For gradient flows of convex functionals of linear growth, which include curve shortening, the following condition gives a pathwise Itô map with an explicit modulus of continuity.

\begin{assumption}[Bounded flux]\label{ass:flux}
There are a separable Hilbert space $\nsp\hookrightarrow H$, continuously and densely embedded, a seminorm $\norm\cdot_E$ on $\nsp$ with $\norm w_E\le c_E\norm w_{\nsp}$, and a constant $c_F$ such that
\[
|\ip\eta w|\le c_F\norm w_E\qquad\text{for all }y\in\dom\pd\Phi,\ \eta\in\pd\Phi(y),\ w\in\nsp.
\]
\end{assumption}

Let $C_0([0,T];\nsp)=\{w\in C([0,T];\nsp):w(0)=0\}$ and $W^{1,2}_{(0)}(0,T;\nsp)=\{w\in W^{1,2}(0,T;\nsp):w(0)=0\}$. Only the value at $t=0$ is prescribed. Given $w\in C_0([0,T];\nsp)$, consider
\begin{equation}\label{eq:integral}
y(t)+\int_0^t\eta(s)\dd s=y_0+\int_0^tB\alpha(s)\dd s+w(t),\qquad\eta(s)\in\pd\Phi(y(s)).
\end{equation}
If $w\in W^{1,2}(0,T;\nsp)$, then \eqref{eq:integral} is \eqref{eq:state} with $f=w'$, and Lemma~\ref{lem:brezis} applies.

\begin{theorem}[Continuity of the Itô map]\label{thm:ito}
Let Assumption~\ref{ass:flux} hold. For $i=1,2$ let $y_{0,i}\in\dom\Phi$, $\alpha_i\in L^2(0,T;U)$ and $w_i\in W^{1,2}_{(0)}(0,T;\nsp)$, and let $y_i$ be the strong solutions of \eqref{eq:integral}. Then for $t\in[0,T]$,
\begin{equation}\label{eq:ito}
\begin{split}
\norm{y_1(t)-y_2(t)}\le{}&\Big(\norm{y_{0,1}-y_{0,2}}^2+4c_F\int_0^t\norm{w_1-w_2}_E\dd s\Big)^{1/2}\\
&+\int_0^t\norm{B(\alpha_1-\alpha_2)}\dd s+\norm{w_1(t)-w_2(t)}.
\end{split}
\end{equation}
Consequently, the map $\Gamma:(y_0,\alpha,w)\mapsto y$ extends uniquely by continuity from $\dom\Phi\times L^2(0,T;U)\times W^{1,2}_{(0)}(0,T;\nsp)$ to a map
\[
\Gamma:\cdom\times L^1(0,T;U)\times C_0([0,T];\nsp)\longrightarrow C([0,T];H),
\]
which is Lipschitz in $(y_0,\alpha)$ and, on bounded sets, $\frac12$-Hölder in $w$. We call $y=\Gamma(y_0,\alpha,w)$ the \emph{limit solution} of \eqref{eq:integral}.
\end{theorem}

\begin{proof}
Put $v_i=y_i-w_i$. Then $v_i'=-\eta_i+B\alpha_i$ with $\eta_i\in\pd\Phi(y_i)$. Write $v=v_1-v_2$, $\Delta w=w_1-w_2$ and $\Delta\alpha=\alpha_1-\alpha_2$. Since $v=(y_1-y_2)-\Delta w$,
\[
\frac12\frac{\dd}{\dd t}\norm v^2=-\ip{\eta_1-\eta_2}{y_1-y_2}+\ip{\eta_1-\eta_2}{\Delta w}+\ip{B\Delta\alpha}{v}.
\]
The first term is nonpositive by monotonicity. By Assumption~\ref{ass:flux} the second is at most $2c_F\norm{\Delta w}_E$. Thus $\phi=\norm v^2$ satisfies $\phi'\le a+2b\sqrt\phi$ with $a=4c_F\norm{\Delta w}_E$ and $b=\norm{B\Delta\alpha}$. For $\delta>0$ the function
\[
\chi(t)=\Big(\big(\phi(0)+\delta+\textstyle\int_0^ta\big)^{1/2}+\int_0^tb\Big)^2
\]
satisfies $\chi'\ge a+2b\sqrt\chi$ (because $\chi^{1/2}\ge(\phi(0)+\delta+\int_0^ta)^{1/2}$) and $\chi(0)>\phi(0)$. A first-crossing argument gives $\phi\le\chi$. Letting $\delta\downarrow0$ and using $\norm{y_1-y_2}\le\norm v+\norm{\Delta w}$ proves \eqref{eq:ito}. By \eqref{eq:ito}, $\Gamma$ is uniformly continuous on the dense subset described, with modulus
\[
\lesssim\norm{\Delta y_0}+\norm{B\Delta\alpha}_{L^1}+\big(T\sup_t\norm{\Delta w}_E\big)^{1/2}+\sup_t\norm{\Delta w}_H,
\]
and the extension statement follows, since $W^{1,2}_{(0)}(0,T;\nsp)$ is dense in $C_0([0,T];\nsp)$ and $C([0,T];H)$ is complete.
\end{proof}

The next result identifies the equation satisfied by a limit solution when $w$ is not differentiable in time. We write $\nsp'$ for the dual of $\nsp$ and embed $H$ in $\nsp'$ by the inner product of $H$.

\begin{proposition}[The equation solved by limit solutions]\label{prop:limit}
Let Assumption~\ref{ass:flux} hold, let $(y_0,\alpha,w)\in\cdom\times L^1(0,T;U)\times C_0([0,T];\nsp)$ and let $y=\Gamma(y_0,\alpha,w)$. Then:
\begin{enumerate}[label=(\alph*)]
\item $\dom\Phi+\nsp\subset\dom\Phi$ and $|\Phi(u+z)-\Phi(u)|\le c_F\norm z_E$ for all $u\in\dom\Phi$, $z\in\nsp$;
\item there is $\eta\in L^\infty(0,T;\nsp')$ with $|\ip{\eta(t)}z|\le c_F\norm z_E$ for all $z\in\nsp$ and a.e.\ $t$, such that
\[
y(t)+\int_0^t\eta\dd r=y_0+\int_0^tB\alpha\dd r+w(t)\qquad\text{in }\nsp',\quad t\in[0,T];
\]
\item $\Phi(y(\cdot))\in L^1(0,T)$, and with $v=y-w$, for all $z\in\dom\Phi$ and $0\le s\le t\le T$,
\[
\frac12\norm{v(t)-z}^2-\frac12\norm{v(s)-z}^2+\int_s^t\Phi(y)\dd r\le\int_s^t\Phi(z+w)\dd r+\int_s^t\ip{B\alpha}{v-z}\dd r.
\]
\end{enumerate}
\end{proposition}

\begin{proof}
(a) The Moreau--Yosida regularisation $\Phi_\lambda$ is differentiable, and its gradient at any point belongs to the range of $\pd\Phi$. By Assumption~\ref{ass:flux}, $|\Phi_\lambda(u+z)-\Phi_\lambda(u)|=|\int_0^1\ip{\nabla\Phi_\lambda(u+rz)}z\dd r|\le c_F\norm z_E$. Let $\lambda\downarrow0$, so that $\Phi_\lambda\uparrow\Phi$ pointwise.

Choose $y_{0,n}\in\dom\Phi$, $\alpha_n\in L^2(0,T;U)$ and $w_n\in W^{1,2}_{(0)}(0,T;\nsp)$ converging to $y_0$, $\alpha$ and $w$ in $H$, $L^1(0,T;U)$ and $C([0,T];\nsp)$. Let $y_n$ be the strong solutions, with selections $\eta_n$, and let $v_n=y_n-w_n$. By Theorem~\ref{thm:ito}, $y_n\to y$ in $C([0,T];H)$.

(b) By Assumption~\ref{ass:flux}, $(\eta_n)$ is bounded in $L^\infty(0,T;\nsp')$, the dual of $L^1(0,T;\nsp)$, so a subsequence converges weakly$^*$ to some $\eta$. The bound $|\ip{\eta(t)}z|\le c_F\norm z_E$ passes to the limit, first for $z$ in a countable dense subset of $\nsp$. Testing \eqref{eq:integral} for $y_n$ with $z\in\nsp$ and letting $n\to\infty$ gives the identity.

(c) Since $v_n'=-\eta_n+B\alpha_n$ and $v_n-z=y_n-(z+w_n)$, the subdifferential inequality gives
\[
\frac12\frac{\dd}{\dd t}\norm{v_n-z}^2\le\Phi(z+w_n)-\Phi(y_n)+\ip{B\alpha_n}{v_n-z}.
\]
Integrate over $[s,t]$ and let $n\to\infty$. By (a), $\Phi(z+w_n)\to\Phi(z+w)$ uniformly in time, and $\int_s^t\Phi(y)\le\liminf\int_s^t\Phi(y_n)$ by lower semicontinuity and Fatou's lemma. The remaining terms converge by uniform convergence of $v_n$ and convergence of $\alpha_n$ in $L^1$.
\end{proof}

\begin{remark}\label{rem:yosida}
Estimate \eqref{eq:ito} depends on the monotone operator only through the flux constant $c_F$. In particular it is stable under Yosida approximation: the Yosida approximation $(\pd\Phi)_\lambda y=\lambda^{-1}(y-J_\lambda y)\in\pd\Phi(J_\lambda y)$, with $J_\lambda$ the resolvent, takes values in the range of $\pd\Phi$, so it satisfies Assumption~\ref{ass:flux} with the same constant, and by \eqref{eq:ito} the limit solutions are the limits of the Yosida-regularised problems. By contrast, the viscous regularisation $\Phi+\frac\eps2\norm\cdot_{\nsp}^2$ does not satisfy Assumption~\ref{ass:flux} uniformly in $\eps$, and its convergence requires a separate argument.
\end{remark}

\subsection{Stochastic control and small-noise large deviations}
Let $W$ be a $Q$-Wiener process on $\nsp$ with $\tr_{\nsp}Q<\infty$. Its paths lie in $C_0([0,T];\nsp)$ almost surely. For a progressively measurable control $\alpha$ with paths in $L^1(0,T;U)$ almost surely, set
\begin{equation}\label{eq:stoch}
y=\Gamma(y_0,\alpha,\sqrt\eps W)\qquad\text{pathwise.}
\end{equation}
Since $\Gamma$ is causal ($y|_{[0,t]}$ depends only on the data restricted to $[0,t]$) and continuous, $y$ is $(\mathcal F_t)$-adapted with continuous paths in $H$. Define the stochastic value function
\[
V^\eps(t,x)=\inf_\alpha\E\Big[\int_t^T\Big(\ell(y)+\frac12\norm\alpha^2\Big)\dd s+\psi(y(T))\Big],
\]
the infimum being over progressively measurable $\alpha$ with values in $K$ and $\E\int_t^T\norm\alpha^2<\infty$.

\begin{proposition}[Small-noise limit of value functions]\label{prop:smallnoise}
Let Assumption~\ref{ass:flux} hold and let $\ell,\psi$ be Lipschitz. Then $|V^\eps(t,x)-V^\eps(t,z)|\le(L_\ell(T-t)+L_\psi)\norm{x-z}$ uniformly in $\eps$, and
\[
|V^\eps(t,x)-V(t,x)|\le C\eps^{1/4},\qquad C=(L_\ell T+L_\psi)\Big[\Big(4c_FT\,\E\sup_t\norm W_E\Big)^{1/2}+\E\sup_t\norm W_H\Big],
\]
for all $(t,x)$ and $0<\eps\le1$.
\end{proposition}

\begin{proof}
The Lipschitz bound follows from \eqref{eq:ito} applied pathwise with the same control and noise, by taking expectations and the infimum. For a fixed (possibly random) control, \eqref{eq:ito} with $w_1=\sqrt\eps W$ and $w_2=0$ gives
\[
\sup_t\norm{y^\eps(t)-y^0(t)}\le\Big(4c_FT\sqrt\eps\sup_t\norm W_E\Big)^{1/2}+\sqrt\eps\sup_t\norm W_H,
\]
and $\sqrt\eps\le\eps^{1/4}$ for $\eps\le1$; by Jensen's inequality the expected costs with and without noise differ by at most $C\eps^{1/4}$. Deterministic controls are admissible for the stochastic problem, so $V^\eps\le V+C\eps^{1/4}$. Conversely, for a random control the noiseless cost is, pathwise, at least $V(t,x)$, because almost every realisation is an admissible deterministic control; taking expectations gives $V\le V^\eps+C\eps^{1/4}$.
\end{proof}

\begin{theorem}[Freidlin--Wentzell large deviation principle]\label{thm:ldp}
Let Assumption~\ref{ass:flux} hold and $y_0\in\cdom$. Then the family $y^\eps=\Gamma(y_0,0,\sqrt\eps W)$ satisfies a large deviation principle in $C([0,T];H)$ with good rate function
\[
I(y)=\inf\Big\{\frac12\int_0^T\norm{h(t)}_{\nsp}^2\dd t:h\in L^2(0,T;\nsp),\ y'+\pd\Phi(y)\ni Q^{1/2}h,\ y(0)=y_0\Big\},
\]
with $\inf\emptyset=+\infty$; the differential inclusion is understood in the limit-solution sense of Theorem~\ref{thm:ito}.
\end{theorem}

\begin{proof}
By Schilder's theorem for Gaussian measures on a separable Banach space \cite[Ch.~12]{daprato-zabczyk}, applied in $C_0([0,T];\nsp)$, $\sqrt\eps W$ satisfies a large deviation principle with good rate function $I_0(w)=\frac12\int_0^T\norm h_{\nsp}^2\dd t$ if $w=\int_0^\cdot Q^{1/2}h$ with $h$ of minimal norm, and $I_0=+\infty$ otherwise. By Theorem~\ref{thm:ito}, $w\mapsto\Gamma(y_0,0,w)$ is continuous on $C_0([0,T];\nsp)$. The contraction principle \cite[Thm.~4.2.1]{dembo-zeitouni} yields a large deviation principle with rate $I(y)=\inf\{I_0(w):\Gamma(y_0,0,w)=y\}$. For $w=\int_0^\cdot Q^{1/2}h\in W^{1,2}$, $\Gamma(y_0,0,w)$ is the solution of the skeleton equation $y'+\pd\Phi(y)\ni Q^{1/2}h$, which gives the stated form of $I$.
\end{proof}

\begin{remark}[Uniformity]\label{rem:uniform}
By \eqref{eq:ito}, the modulus of continuity of $w\mapsto\Gamma(y_0,0,w)$ does not depend on $y_0$. If $\sqrt\eps W$ is within $\delta$ of a path or of a level set of $I_0$, then $y^\eps$ is within a distance $\omega(\delta)$, independent of $y_0$, of its image. The large deviation principle therefore holds uniformly over initial data in bounded subsets of $\cdom$ in the sense of Freidlin and Wentzell \cite[\S5.6]{dembo-zeitouni}. This is the input needed for exit-time asymptotics from domains of attraction.
\end{remark}

\section{The linear prototype: the Hodge heat flow, Riccati equations and cohomology}\label{sec:hodge}
Jost begins his analysis \cite[\S3.1]{jost} with the Milgram--Rosenbloom proof of the Hodge theorem: the heat flow $\pd_t\omega=-\Delta_H\omega$ on $k$-forms, $\Delta_H=dd^*+d^*d$, converges to the harmonic representative of the cohomology class of $\omega_0$. This linear flow shows explicitly how topology enters the control and filtering problems.

Let $(M,g)$ be closed and oriented, and let $H=L^2\Omega^k(M)$. The Hodge decomposition
\[
H=\Hil^k\oplus dL^2\Omega^{k-1}\oplus d^*L^2\Omega^{k+1}=:\Hil^k\oplus H^\perp
\]
reduces $\Delta_H$, $\dim\Hil^k=b_k(M)$, and $\Delta_H\ge\lambda_1^{(k)}>0$ on $H^\perp$. Consider the stochastic controlled Hodge flow and an observation process
\begin{align}
\dd\omega&=(-\Delta_H\omega+B\alpha)\dd t+Q^{1/2}\dd W,\label{eq:hodge}\\
\dd Y&=C\omega\dd t+\dd\widetilde W,\label{eq:hodge-obs}
\end{align}
with $B\in\mathcal L(U,H)$, $C\in\mathcal L(H,\R^m)$, $Q\ge0$ of trace class, and independent Wiener processes $W$, $\widetilde W$, independent of a Gaussian initial state $\omega_0\sim N(m_0,P_0)$ with $P_0>0$.

\begin{assumption}\label{ass:hodge}
The data are adapted to the Hodge splitting: there are orthogonal decompositions $U=U_{\Hil}\oplus U_\perp$ and $\R^m=\R^{m_{\Hil}}\oplus\R^{m_\perp}$ such that $B=B_{\Hil}\oplus B_\perp$, $C=C_{\Hil}\oplus C_\perp$ and $Q=Q_{\Hil}\oplus Q_\perp$ are block diagonal with respect to $\Hil^k\oplus H^\perp$, and $P_0=P_0^{\Hil}\oplus P_0^\perp$.
\end{assumption}

The orthogonality of the observation channels is needed: if $C_{\Hil}$ and $C_\perp$ had overlapping ranges in $\R^m$, then $C^*C$ would contain the cross terms $C_{\Hil}^*C_\perp$ and the Riccati equation below would couple the two blocks.

The Kalman--Bucy filter $\hat\omega_t=\E[\omega_t\mid\mathcal F^Y_t]$ satisfies $\dd\hat\omega=(-\Delta_H\hat\omega+B\alpha)\dd t+P_tC^*(\dd Y-C\hat\omega\dd t)$. Its error covariance $P_t$ solves the operator Riccati equation \cite{bdfm,curtain-zwart}
\begin{equation}\label{eq:riccati}
\dot P=-\Delta_HP-P\Delta_H+Q-PC^*CP,\qquad P(0)=P_0,
\end{equation}
in the mild (or weak) sense.

\begin{theorem}[Filtering the cohomology class]\label{thm:hodge}
Let Assumption~\ref{ass:hodge} hold. Then $P_t=P_t^{\Hil}\oplus P_t^\perp$, and:
\begin{enumerate}[label=(\alph*)]
\item The harmonic block solves the $b_k\times b_k$ matrix Riccati equation $\dot P^{\Hil}=Q_{\Hil}-P^{\Hil}C_{\Hil}^*C_{\Hil}P^{\Hil}$. If $Q_{\Hil}=0$, so that the noise does not move the cohomology class, then
\[
P_t^{\Hil}=\big((P_0^{\Hil})^{-1}+tC_{\Hil}^*C_{\Hil}\big)^{-1}.
\]
In this case, if $C_{\Hil}$ is injective, then $tP_t^{\Hil}\to(C_{\Hil}^*C_{\Hil})^{-1}$, so the error decays like $t^{-1}$ and not faster. In general let $\mathcal K=\ker C_{\Hil}$ and $d=\dim\mathcal K\le b_k(M)$. Then $P_t^{\Hil}$ converges to a nonnegative matrix of rank $d$ whose range is contained in $\mathcal K$: $d$ directions of the cohomology class are never learned, and the remaining $b_k-d$ are learned at the rate $t^{-1}$.
\item The orthogonal block converges, exponentially fast, to the unique nonnegative stationary solution $P^\perp_\infty$ of the algebraic Riccati equation on $H^\perp$.
\item For the deterministic linear--quadratic regulator with cost $\int_0^\infty(\norm{C\omega}^2+\norm\alpha^2)\dd t$, the value is finite for every initial state and the optimal closed loop is exponentially stable if and only if $B_{\Hil}U_{\Hil}=\Hil^k$ and $C_{\Hil}$ is injective on $\Hil^k$. The harmonic (cohomological) modes are thus the only obstruction to optimal stabilisation of the Hodge flow.
\end{enumerate}
\end{theorem}

\begin{proof}
Under Assumption~\ref{ass:hodge} every operator in \eqref{eq:riccati} commutes with the orthogonal projection onto $\Hil^k$, and $\Delta_H|_{\Hil^k}=0$. Uniqueness of mild solutions of \eqref{eq:riccati} \cite[Part~IV]{bdfm} implies that the solution is block diagonal, and on $\Hil^k$ the equation is the stated matrix Riccati equation.

(a) When $Q_{\Hil}=0$, the inverse $R=(P^{\Hil})^{-1}$ satisfies $\dot R=-R\dot P^{\Hil}R=C_{\Hil}^*C_{\Hil}$, so $R_t=R_0+tC_{\Hil}^*C_{\Hil}$. If $C_{\Hil}$ is injective, $tP_t^{\Hil}=(t^{-1}R_0+C_{\Hil}^*C_{\Hil})^{-1}\to(C_{\Hil}^*C_{\Hil})^{-1}$. In general, decompose $\Hil^k=\mathcal K\oplus\mathcal K^\perp$ and write
\[
R_0=\begin{pmatrix}a&b\\b^*&c\end{pmatrix},\qquad C_{\Hil}^*C_{\Hil}=\begin{pmatrix}0&0\\0&D\end{pmatrix},\qquad D>0\text{ on }\mathcal K^\perp.
\]
By the block-inversion formula, $R_t^{-1}$ has upper-left block $(a-b(c+tD)^{-1}b^*)^{-1}\to a^{-1}$, and its off-diagonal and lower-right blocks are $O(t^{-1})$. Since $R_0>0$, its compression $a$ to $\mathcal K$ is positive definite, so the limit $\begin{pmatrix}a^{-1}&0\\0&0\end{pmatrix}$ has rank $d$. The lower-right block is $(c+tD-b^*a^{-1}b)^{-1}=t^{-1}D^{-1}+O(t^{-2})$, which gives the rate on $\mathcal K^\perp$.

(b) On $H^\perp$ the semigroup $e^{-t\Delta_H}$ is exponentially stable with rate $\lambda_1^{(k)}$, so the pair $(-\Delta_H,C_\perp)$ is detectable and $(-\Delta_H,Q_\perp^{1/2})$ is stabilisable. The convergence theory for Riccati equations with exponentially stable generators \cite[Part~V]{bdfm} gives convergence to the unique nonnegative stationary solution. The rate is exponential because $P_t-P_\infty$ is represented through the closed-loop evolution operators, which are exponentially stable.

(c) The control problem splits into independent problems on $\Hil^k$ and on $H^\perp$. On $H^\perp$ the generator is exponentially stable, and the problem has finite value and an exponentially stable optimal closed loop \cite{bdfm,curtain-zwart}. On $\Hil^k$ the generator vanishes and the problem is the finite-dimensional regulator for $\dot\omega=B_{\Hil}\alpha$. If $B_{\Hil}U_{\Hil}=\Hil^k$ and $C_{\Hil}$ is injective, the pair $(0,B_{\Hil})$ is controllable and $(C_{\Hil},0)$ is observable, so the regulator has a stabilising optimal feedback. If $C_{\Hil}$ is not injective, a harmonic mode $\omega\in\ker C_{\Hil}$ carries no cost, the optimal control leaves it untouched and it remains constant. If $B_{\Hil}U_{\Hil}\ne\Hil^k$ and $C_{\Hil}$ is injective, a mode orthogonal to $B_{\Hil}U_{\Hil}$ is unaffected by every control, remains constant and makes the cost infinite.
\end{proof}

\begin{remark}\label{rem:hodge}
Theorem~\ref{thm:hodge} is elementary. If $Q_{\Hil}=0$, none of the $b_k(M)$ harmonic modes of the error covariance decays exponentially: $d$ of them persist and the others decay like $t^{-1}$. The complementary block converges exponentially to the stationary value $P^\perp_\infty$, which is nonzero in general and vanishes when $Q_\perp=0$. In the nonlinear flows below, control or noise likewise acts through directions on which the flow is not dissipative: the area of a surface under the Ricci flow (\S\ref{sec:surfaces}), the central part of the Hermitian Yang--Mills flow (\S\ref{sec:hym}), and the scale and clock variables of the homothetic stochastic Ricci flow (\S\ref{sec:ricci-filter}).
\end{remark}

\section{Curve shortening flow}\label{sec:csf}

\subsection{Geometry}
A family of immersed plane curves $\gamma(\cdot,t)$ moves by curve shortening if $\pd_t\gamma=\kappa N$, where $\kappa$ is the curvature and $N$ the inward unit normal. It is the $L^2(\dd s)$-gradient flow of length. Gage and Hamilton \cite{gage-hamilton} proved that convex closed curves shrink to round points, and Grayson \cite{grayson} that embedded closed curves become convex before collapsing. The flow is a one-dimensional model for singularity formation, since its singularities for embedded curves are modelled on the shrinking circle. For control and stochastic analysis we use two descriptions.
\begin{enumerate}[label=(\roman*)]
\item \emph{Graphs over the circle.} Let $\T=\R/\mathbb Z$. A curve in the flat cylinder $\T\times\R$ (equivalently, a $1$-periodic entire graph in the plane) of the form $\{(x,u(x,t))\}$ moves by curve shortening, up to tangential reparametrisation, if and only if
\begin{equation}\label{eq:graph}
\pd_tu=\frac{u_{xx}}{1+u_x^2}=\big(\arctan u_x\big)_x,
\end{equation}
since the vertical velocity of a graph moving with normal speed $\kappa=u_{xx}(1+u_x^2)^{-3/2}$ is $\kappa\sqrt{1+u_x^2}$.
\item \emph{Support function of convex curves.} If $\gamma$ is strictly convex with support function $h(\theta,t)$ in the normal angle $\theta\in\R/2\pi\mathbb Z$, then $\kappa=(h_{\theta\theta}+h)^{-1}$ and the flow is $\pd_th=-\kappa$ \cite{gage-hamilton}.
\end{enumerate}

\subsection{The convex structure of the graph flow}
Let
\[
G(p)=p\arctan p-\tfrac12\log(1+p^2),\qquad G'(p)=\arctan p,\qquad G''(p)=\frac1{1+p^2}>0.
\]
Then $G\ge0$ is strictly convex and $\frac\pi2$-Lipschitz, $G(p)\ge|p|-2$, and its recession function is $G^\infty(p)=\frac\pi2|p|$. (For the lower bound, $p\mapsto G(p)-|p|+2$ is even, and on $p\ge0$ its derivative $\arctan p-1$ vanishes only at $p=\tan1$, where the function equals $2+\log\cos1>0$.) On $H=L^2(\T)$ define
\begin{equation}\label{eq:Phi}
\Phi(u)=\int_\T G(u^a_x)\dd x+\frac\pi2|D^su|(\T)\ \ \text{if }u\in BV(\T),\qquad\Phi(u)=+\infty\ \ \text{otherwise},
\end{equation}
where $Du=u^a_x\dd x+D^su$ is the Lebesgue decomposition. By the Goffman--Serrin theorem \cite[\S5.5]{afp}, $\Phi$ is the $L^1$-lower semicontinuous envelope of $u\mapsto\int G(u_x)$ on $W^{1,1}(\T)$. Hence it is convex and lower semicontinuous on $L^2(\T)$.

\begin{lemma}\label{lem:subdiff}
For $u\in W^{2,2}(\T)$, $\pd\Phi(u)=\{-(\arctan u_x)_x\}$. Consequently \eqref{eq:graph} is the equation $u'+\pd\Phi(u)\ni0$.
\end{lemma}

\begin{proof}
For $u\in W^{2,2}$ and $v\in BV$, convexity of $G$ and the inequality $\frac\pi2|D^sv|\ge\int\arctan(u_x)\dd D^sv$ (valid because $|\arctan u_x|\le\frac\pi2$) give
\[
\Phi(v)\ge\Phi(u)+\int\arctan(u_x)(v^a_x-u_x)\dd x+\int\arctan(u_x)\dd D^sv.
\]
Integrating by parts ($\arctan u_x\in W^{1,2}(\T)\subset C(\T)$), the right side is $\Phi(u)+\ip{-(\arctan u_x)_x}{v-u}$, so $-(\arctan u_x)_x\in\pd\Phi(u)$. Conversely, if $\eta\in\pd\Phi(u)$ and $w\in C^\infty(\T)$, then $u\pm sw\in W^{1,1}$ and $\pm s\ip\eta w\le\int(G(u_x\pm sw_x)-G(u_x))\dd x$; dividing by $s\downarrow0$ gives $\ip\eta w=\int\arctan(u_x)w_x\dd x$, so $\eta=-(\arctan u_x)_x$.
\end{proof}

Thus \eqref{eq:graph} is the $L^2(\dd x)$-gradient flow of $\Phi$, not of the graph length $\int\sqrt{1+u_x^2}$. It is also the gradient flow of length in the metric $\ip vw_u=\int vw(1+u_x^2)^{-1/2}\dd x$. Indeed $\dd\Len(u)[w]=-\int\kappa w\dd x$, and $\kappa\sqrt{1+u_x^2}=u_{xx}/(1+u_x^2)$.

\begin{lemma}\label{lem:csf-hyp}
$\Phi$ satisfies Assumption~\ref{ass:compact}. It also satisfies Assumption~\ref{ass:flux} with $\nsp=H^1(\T)$, $\norm w_E=\norm{w_x}_{L^1(\T)}$ and $c_F=\pi/2$. Precisely,
\begin{equation}\label{eq:flux}
|\ip\eta w|\le\frac\pi2\norm{w_x}_{L^1}\qquad\text{for all }u\in\dom\pd\Phi,\ \eta\in\pd\Phi(u),\ w\in W^{1,1}(\T).
\end{equation}
Moreover $\ip\eta1=0$ for all $\eta\in\pd\Phi(u)$.
\end{lemma}

\begin{proof}
If $\Phi(u)\le c$ and $\norm u_{L^2}\le c$, then $|Du|(\T)\le\Phi(u)+2\le c+2$, so $u$ is bounded in $BV(\T)\hookrightarrow L^\infty(\T)$. By Helly's selection theorem the set is precompact in $L^1$, hence in $L^2$ by interpolation with the $L^\infty$ bound. It is closed by lower semicontinuity of $\Phi$ and of the norm, hence compact.

For \eqref{eq:flux}, fix $\eta\in\pd\Phi(u)$, $w\in W^{1,1}$ and $s\in\R$. Adding $sw$ changes only the absolutely continuous part of $Du$. Since $G$ is $\frac\pi2$-Lipschitz,
\[
s\ip\eta w\le\Phi(u+sw)-\Phi(u)=\int_\T\big(G(u^a_x+sw_x)-G(u^a_x)\big)\dd x\le\frac\pi2|s|\,\norm{w_x}_{L^1}.
\]
Since $s$ is arbitrary in sign, \eqref{eq:flux} follows. Taking $w=1$ gives $\ip\eta1=0$.
\end{proof}

The bounded-flux inequality \eqref{eq:flux} reflects the fact that the curve shortening flux $\arctan u_x$ is bounded by $\pi/2$ whatever the slope. The stochastic theory below depends on it, and it has no analogue for the Navier--Stokes nonlinearity. Note also that the mean $\bar u=\int_\T u$ is conserved by \eqref{eq:graph}.

\subsection{Optimal control}
Let $U$ be a Hilbert space and $B\in\mathcal L(U,L^2(\T))$, and consider
\begin{equation}\label{eq:csf-control}
\pd_tu=(\arctan u_x)_x+B\alpha(t),\qquad u(0)=u_0,
\end{equation}
interpreted as $u'+\pd\Phi(u)\ni B\alpha$, with cost \eqref{eq:bolza}. Natural choices are the tracking cost $\ell(u)=\frac12\norm{u-u_{\mathrm{ref}}}_{L^2}^2$ and, as terminal cost, the relaxed length
\[
\psi(u)=\Len(u):=\int_\T\sqrt{1+(u^a_x)^2}\dd x+|D^su|(\T),
\]
which is convex and lower semicontinuous, but not continuous, on $L^2(\T)$. Theorem~\ref{thm:csf-oc} covers both. The results on the value function in Theorem~\ref{thm:csf-hjb} require Lipschitz or bounded Lipschitz costs. They apply, for example, to the truncated tracking cost $\ell(u)=\frac12\min\{\norm{u-u_{\mathrm{ref}}}_{L^2},r\}^2$, which is bounded and has Lipschitz constant $r$, but not to the relaxed length.

\begin{theorem}[Optimal control of curve shortening]\label{thm:csf-oc}
Let $u_0\in BV(\T)$, let $K\subset U$ be nonempty, closed and convex, and let $\ell,\psi:L^2(\T)\to\R\cup\{+\infty\}$ be lower semicontinuous and bounded below, with $J(u_0;\cdot)\not\equiv+\infty$. Then an optimal control $\alpha^*\in\mathcal U_K$ exists for \eqref{eq:csf-control}, and the optimal trajectory satisfies $u^*\in W^{1,2}(0,T;L^2(\T))\cap L^\infty(0,T;BV(\T))$.
\end{theorem}

\begin{proof}
By Lemma~\ref{lem:csf-hyp}, the proof of Theorem~\ref{thm:exist} applies. That proof used continuity of $\ell$ and $\psi$ only to pass to the limit in the cost. With lower semicontinuity and a lower bound, Fatou's lemma gives $\int\ell(u^*)\le\liminf\int\ell(u_n)$, and $\psi(u^*(T))\le\liminf\psi(u_n(T))$, which suffices. The regularity follows from \eqref{eq:energy} and $|Du|(\T)\le\Phi(u)+2$.
\end{proof}

\begin{theorem}[Value function and HJB equation]\label{thm:csf-hjb}
Let $\ell$ and $\psi$ be Lipschitz on $L^2(\T)$. Then the value function $V(t,u)$ of \eqref{eq:csf-control} satisfies
\[
|V(t,u)-V(t,v)|\le(L_\ell(T-t)+L_\psi)\norm{u-v}_{L^2}\qquad\text{for all }u,v\in L^2(\T),
\]
and the dynamic programming principle. If $K$ is bounded and $\ell,\psi$ are also bounded, $V$ is the unique viscosity solution, in the sense of \cite{crandall-lions-vi,tataru}, of
\[
\pd_tV+\ip{(\arctan u_x)_x}{DV}+\min_{a\in K}\Big\{\ip{Ba}{DV}+\frac12\norm a^2\Big\}+\ell(u)=0,\qquad V(T)=\psi,
\]
in the class described in Proposition~\ref{prop:visc}. The pairing $\ip{(\arctan u_x)_x}{DV}$ is understood through the semiflow generated by $-\pd\Phi$.
\end{theorem}

\begin{proof}
This is Theorem~\ref{thm:dpp} and Proposition~\ref{prop:visc} with $\Phi$ from \eqref{eq:Phi}. Note that $\cdom=L^2(\T)$, since $BV(\T)$ is dense in $L^2(\T)$, and that $0\in\pd\Phi(0)$, since $\Phi\ge0=\Phi(0)$.
\end{proof}

\begin{remark}[$V$ is not uniformly continuous on bounded sets]\label{rem:nonuniform}
Take $K=\{0\}$, $\ell=0$, $\psi(u)=\min\{\norm u_{L^2},1\}$ and $u_n(x)=\sqrt2\sin(2\pi nx)$, so that $V(t,u)=\psi(S(T-t)u)$ and $V(T,u_n)=1$. The function $v(t)=S(t)u_n$ has mean zero and period $1/n$, so $\norm v_{L^2}\le\sup|v|\le|Dv|(\T)/(2n)$. For $\eta\in\pd\Phi(v)$ we have $\ip\eta v\ge\Phi(v)-\Phi(0)\ge|Dv|(\T)-2$, and therefore
\[
\frac12\frac{\dd}{\dd t}\norm v_{L^2}^2\le-2n\norm v_{L^2}+2.
\]
If $n\ge4$ and $\norm v_{L^2}\ge n^{-1/2}$, this gives $\frac{\dd}{\dd t}\norm v_{L^2}\le-2n+2\sqrt n\le-n$. Since $\norm{u_n}_{L^2}=1$, it follows that $V(T-\frac1n,u_n)=\norm{S(1/n)u_n}_{L^2}\le n^{-1/2}$, while $V(T,u_n)=1$. This is why the class in Proposition~\ref{prop:visc} is defined through the semigroup.
\end{remark}

\begin{remark}[Comparison with the Navier--Stokes case]\label{rem:ns}
In \cite{sritharan91,sritharan00} the value function of the controlled Navier--Stokes equations is only locally Lipschitz, with a constant depending on the enstrophy, and uniqueness for the HJB equation required localisation and, for the stochastic problem, hyperviscous regularisation. For curve shortening the $L^2$-contraction is global, so the value function is globally Lipschitz in $L^2$ and no regularisation is required. 
\end{remark}

\subsection{Stochastic curve shortening with additive noise}
Let $W$ be a $Q$-Wiener process on $H^1(\T)$ with $\tr_{H^1}Q<\infty$, and consider
\begin{equation}\label{eq:scsf}
\dd u=\big((\arctan u_x)_x+B\alpha\big)\dd t+\sqrt\eps\dd W,\qquad u(0)=u_0\in L^2(\T).
\end{equation}

\begin{theorem}[Pathwise solution theory]\label{thm:csf-path}
For every $u_0\in L^2(\T)$, every progressively measurable $\alpha$ with paths in $L^1(0,T;U)$ almost surely, and every $\eps\ge0$, the limit solution $u=\Gamma(u_0,\alpha,\sqrt\eps W)$ of \eqref{eq:scsf} exists and is unique. It is adapted with paths in $C([0,T];L^2(\T))$. Almost surely, for two solutions driven by data $(u_{0,i},\alpha_i,W_i)$,
\begin{align*}
\sup_{t\le T}\norm{u_1(t)-u_2(t)}_{L^2}\le{}&\Big(\norm{u_{0,1}-u_{0,2}}_{L^2}^2+2\pi\sqrt\eps\int_0^T\norm{\pd_x(W_1-W_2)}_{L^1}\dd s\Big)^{1/2}\\
&+\int_0^T\norm{B(\alpha_1-\alpha_2)}\dd s+\sqrt\eps\sup_t\norm{W_1-W_2}_{L^2}.
\end{align*}
In particular, solutions driven by the same noise and control are $L^2$-contractive: $\norm{u_1(t)-u_2(t)}_{L^2}\le\norm{u_1(s)-u_2(s)}_{L^2}$ for $s\le t$.
\end{theorem}

\begin{proof}
This is Theorem~\ref{thm:ito} with $c_F=\pi/2$ (Lemma~\ref{lem:csf-hyp}), applied pathwise; the contraction statement uses the flow property.
\end{proof}

\begin{remark}\label{rem:esr}
By Proposition~\ref{prop:limit}, the paths of $u$ lie in $L^1(0,T;BV(\T))$ almost surely. Moreover the functional $\eta(t)$ is bounded by $\frac\pi2\norm{z_x}_{L^1}$ on $H^1(\T)$, so by the Hahn--Banach theorem $\eta(t)=-\pd_xq(t)$ with $\norm{q(t)}_{L^\infty}\le\pi/2$. Hence $\dd u=(\pd_xq+B\alpha)\dd t+\sqrt\eps\dd W$ in the dual of $H^1(\T)$, with $q=\arctan u_x$ for smooth solutions. Es-Sarhir and von Renesse \cite{es-sarhir-vr} constructed solutions of \eqref{eq:scsf} with $\alpha=0$ by a variational approximation. We do not prove here that the two notions of solution coincide.
\end{remark}

\begin{theorem}[Large deviations for stochastic curve shortening]\label{thm:csf-ldp}
Let $\alpha=0$ and $u_0\in L^2(\T)$. As $\eps\to0$, the solutions $u^\eps$ of \eqref{eq:scsf} satisfy a large deviation principle in $C([0,T];L^2(\T))$ with good rate function
\[
I(u)=\inf\Big\{\frac12\int_0^T\norm h_{H^1}^2\dd t:\ \pd_tu=(\arctan u_x)_x+Q^{1/2}h,\ u(0)=u_0\Big\}.
\]
The large deviation principle holds uniformly for $u_0$ in bounded subsets of $L^2(\T)$.
\end{theorem}

\begin{proof}
This is Theorem~\ref{thm:ldp} and Remark~\ref{rem:uniform} with Lemma~\ref{lem:csf-hyp}.
\end{proof}

\begin{remark}[Stochastic control and the small-noise limit]\label{rem:csf-stoch}
By Proposition~\ref{prop:smallnoise}, the stochastic value function $V^\eps$ of \eqref{eq:scsf} is Lipschitz in $L^2$ uniformly in $\eps$, and $|V^\eps-V|=O(\eps^{1/4})$ uniformly. When the control enters through the noise channel ($B=Q^{1/2}\Lambda$), the backward-SDE approach of Fuhrman and Tessitore \cite{fuhrman-tessitore} gives a mild solution of the second-order HJB equation, with optimal feedback $\alpha^*=-\Lambda^*Q^{1/2}DV^\eps$, provided its structural hypotheses can be verified for the nonlinear drift. A full second-order viscosity theory for \eqref{eq:scsf} with the unbounded nonlinear term remains open; see \cite{fgs} for the state of the art.
\end{remark}

\subsection{Long-time behaviour}\label{sec:csf-long}
Since the mean is conserved by the drift, the mean of $u$ is a Brownian motion whenever $W$ has a nonzero mean component. We therefore assume that $W$ takes values in the mean-zero subspace $\dot H^1(\T)$ and work on $\dot L^2(\T)$, which is invariant by Lemma~\ref{lem:csf-hyp}.

\begin{proposition}\label{prop:feller}
Let $(P_t)$ be the transition semigroup of \eqref{eq:scsf} with $\alpha=0$ on $\dot L^2(\T)$. Then $(P_t)$ is Feller, maps bounded Lipschitz functions to bounded Lipschitz functions with no larger Lipschitz constant, and is non-expansive in the $L^2$-Wasserstein distance: $\mathcal W_2(\mu P_t,\nu P_t)\le\mathcal W_2(\mu,\nu)$.
\end{proposition}

\begin{proof}
Couple the two initial laws optimally and drive both solutions with the same $W$. Theorem~\ref{thm:csf-path} gives $\norm{u_1(t)-u_2(t)}\le\norm{u_1(0)-u_2(0)}$ pathwise, which proves all three statements.
\end{proof}

The contraction is not strict. The dissipation $\int(\arctan u_{1,x}-\arctan u_{2,x})(u_{1,x}-u_{2,x})$ degenerates where slopes are large, which is the defect of coercivity identified in \cite{es-sarhir-vr}. Es-Sarhir, von Renesse and Stannat \cite{es-sarhir-vrs} proved existence of an invariant measure and polynomial stability for additive noise. Exponential ergodicity is not known. Ergodic control and exponential filter stability for curve shortening remain open (\S\ref{sec:open}).

\subsection{Convex curves: an isoperimetric feedback}\label{sec:iso}
For a smooth, strictly convex, closed curve moving with inward normal velocity $\mathcal V=\kappa+a$, where $a$ is a control, the length and enclosed area satisfy $\frac{\dd}{\dd t}L=-\int\kappa\mathcal V\dd s$ and $\frac{\dd}{\dd t}A=-\int\mathcal V\dd s$. Using $\int\kappa\dd s=2\pi$ and $L\int(\kappa-2\pi/L)^2\dd s=L\int\kappa^2\dd s-4\pi^2$, the isoperimetric deficit $D=L^2-4\pi A\ge0$ evolves by
\begin{equation}\label{eq:deficit}
\frac{\dd D}{\dd t}=-2L\int\Big(\kappa-\frac{2\pi}L\Big)^2\dd s-2\int a\,(L\kappa-2\pi)\dd s.
\end{equation}

\begin{proposition}[Isoperimetric feedback]\label{prop:iso}
Let $c\ge0$ and consider the feedback $a=c(L\kappa-2\pi)$. Along any smooth strictly convex solution of the closed-loop flow,
\[
\frac{\dd D}{\dd t}=-2L(1+cL)\int\Big(\kappa-\frac{2\pi}L\Big)^2\dd s\le0.
\]
In the time variable $t'$ with $\dd t'=(1+cL)\dd t$, the closed loop becomes the non-local flow $\mathcal V=\kappa-\frac{2\pi c}{1+cL}$. This interpolates between curve shortening ($c=0$) and Gage's area-preserving flow $\mathcal V=\kappa-2\pi/L$ ($c\to\infty$). The control effort is $\int a^2\dd s=c^2L^2\int(\kappa-2\pi/L)^2\dd s$, so that, for $c>0$,
\[
-\frac{\dd D}{\dd t}=\frac{2(1+cL)}{c^2L}\int a^2\dd s:
\]
the rate of dissipation of the deficit per unit of instantaneous control effort is determined by the gain and the current length alone, and decreases as the gain grows.
\end{proposition}

\begin{proof}
From the formulas for $\dot L$ and $\dot A$, $\dot D=2L\dot L-4\pi\dot A=-2\int\mathcal V(L\kappa-2\pi)\dd s$, and $\int\kappa(L\kappa-2\pi)\dd s=L\int\kappa^2-4\pi^2=L\int(\kappa-2\pi/L)^2$. This is \eqref{eq:deficit}. Insert the feedback and use $\int(L\kappa-2\pi)^2\dd s=L^2\int(\kappa-2\pi/L)^2\dd s$. The time-change statement follows from $\mathcal V=(1+cL)\big(\kappa-\frac{2\pi c}{1+cL}\big)$, and the last identity from the two preceding formulas.
\end{proof}

\begin{remark}\label{rem:gage}
Gage \cite{gage86} proved that the area-preserving flow keeps convex curves convex and makes them converge to circles. By Proposition~\ref{prop:iso}, his flow is the high-gain limit of an isoperimetric feedback. The proposition assumes a smooth strictly convex solution. Well-posedness and convergence for finite gain $c>0$ are not addressed here.
\end{remark}

\section{The harmonic map heat flow under control}\label{sec:hm}

\subsection{The Eells--Sampson theory}
Let $(M,g)$ and $(N,h)$ be compact Riemannian manifolds without boundary, $\dim M=m$. The energy of $u:M\to N$ is $E(u)=\int_Me(u)\dd V$ with $e(u)=\frac12|du|^2$, and its negative $L^2$-gradient is the tension field $\tau(u)=\tr_g\nabla du$. The harmonic map heat flow
\begin{equation}\label{eq:hmf}
\pd_tu=\tau(u),\qquad u(0)=u_0,
\end{equation}
was introduced by Eells and Sampson \cite{eells-sampson}. Jost \cite[\S\S3.2--3.4]{jost} gives a complete parabolic proof of the theorem of Eells--Sampson and Al'ber: if $N$ has nonpositive sectional curvature, then \eqref{eq:hmf} exists for all time and converges, along a subsequence, to a harmonic map homotopic to $u_0$. Hartman \cite{hartman} added uniqueness within homotopy classes when $K_N<0$, up to the known exceptions. The key ingredient is the Bochner formula \cite[\S3.3]{jost}
\begin{equation}\label{eq:bochner}
(\pd_t-\Delta)e(u)=-|\nabla du|^2-\ip{du(\Ric^Me_\alpha)}{du(e_\alpha)}+\ip{R^N(du\,e_\alpha,du\,e_\beta)du\,e_\beta}{du\,e_\alpha}.
\end{equation}
When $K_N\le0$ the last term is nonpositive. With $\kappa_M:=2\max\{0,-\min\Ric^M\}$ this gives $(\pd_t-\Delta)e\le-|\nabla du|^2+\kappa_Me$.

\subsection{Controlled flows and a controlled Eells--Sampson theorem}
A natural class of controls is that of \emph{feedback fields on the target}: time-dependent vector fields on $N$ that may also depend on the source point. For $k\ge2$ and $\beta\in(0,1)$ let
\[
\mathcal X^{k,\beta}=\big\{X\in C^{k,\beta}([0,T]\times M\times N;TN):X(t,x,y)\in T_yN\big\},
\]
with Hölder norms taken in all variables, and consider
\begin{equation}\label{eq:chmf}
\pd_tu=\tau(u)+X(t,x,u),\qquad u(0)=u_0.
\end{equation}
For $X\in\mathcal X^{k,\beta}$ let $K_X=\sup\big(|X|+|\nabla^xX|+|\nabla^NX|\big)$, where $\nabla^xX$ and $\nabla^NX$ denote covariant derivatives in the source and target directions.

\begin{theorem}[Controlled Eells--Sampson theorem]\label{thm:ces}
Assume $K_N\le0$, let $u_0$ be smooth and let $X\in\mathcal X^{k,\beta}$. Then \eqref{eq:chmf} has a unique classical solution $u\in C^{2+\beta,1+\beta/2}([0,T]\times M)$, and
\begin{align}
\sup_Me(u(t))&\le e^{(\kappa_M+3K_X)t}\Big(\sup_Me(u_0)+K_Xt\Big),\label{eq:grad-bound}\\
E(u(t))+\frac12\int_0^t\norm{\pd_su}_{L^2}^2\dd s&\le E(u_0)+\frac12\int_0^t\norm{X(s,\cdot,u)}_{L^2}^2\dd s.\label{eq:hm-energy}
\end{align}
\end{theorem}

\begin{proof}
\emph{Short-time existence and uniqueness.} After an isometric embedding $N\hookrightarrow\R^K$ (as in \cite[\S3.3]{jost}), \eqref{eq:chmf} becomes the semilinear parabolic system $\pd_tu-\Delta u=A(u)(du,du)+X(t,x,u)$ for maps with values in $N$, with $A$ the second fundamental form. The standard contraction argument in parabolic Hölder spaces gives a unique local solution, which stays in $N$ because $X$ is tangent to $N$.

\emph{Gradient bound.} The control contributes to $(\pd_t-\Delta)e$ the term \[\ip{du(e_\alpha)}{(\nabla^xX)(e_\alpha)+\nabla^NX(du\,e_\alpha)},\] which satisfies
\[
\big|\ip{du(e_\alpha)}{(\nabla^xX)(e_\alpha)+\nabla^NX(du\,e_\alpha)}\big|\le K_X\big(|du|+|du|^2\big)\le K_X(1+3e),
\]
where we used $|du|\le\frac12+e$, valid since $|du|^2=2e$. Combining with \eqref{eq:bochner} for $K_N\le0$,
\[
(\pd_t-\Delta)e\le-|\nabla du|^2+(\kappa_M+3K_X)e+K_X.
\]
With $\lambda=\kappa_M+3K_X$, the function $e^{-\lambda t}e-K_Xt$ is a subsolution of the heat equation, and the parabolic maximum principle gives \eqref{eq:grad-bound}.

\emph{Energy inequality.} We have $\frac{\dd}{\dd t}E=-\int\ip{\tau(u)}{\pd_tu}=-\norm{\pd_tu}^2+\ip X{\pd_tu}\le-\frac12\norm{\pd_tu}^2+\frac12\norm X^2$; integrate.

\emph{Global existence.} With the $C^0$ bound on $du$ from \eqref{eq:grad-bound}, the right side of the embedded system is bounded, so $L^p$ parabolic estimates give $C^{1+\gamma,(1+\gamma)/2}$ bounds and Schauder estimates give $C^{2+\beta,1+\beta/2}$ bounds on $[0,T]\times M$, uniformly in terms of $\norm X_{C^{k,\beta}}$ \cite[\S3.3]{jost}. The solution therefore extends to $[0,T]$.
\end{proof}

\subsection{Existence of optimal feedback fields}
Let $\mathcal X_\rho=\{X\in\mathcal X^{k,\beta}:\norm X_{C^{k,\beta}}\le\rho\}$. By the Arzelà--Ascoli theorem $\mathcal X_\rho$ is precompact in $C^k$, and it is closed in $C^k$ because the Hölder norm is lower semicontinuous under uniform convergence. Hence it is compact in $C^k$. Consider
\[
J(u_0;X)=\int_0^T\Big(\int_M\ell(x,u(t,x))\dd V+\frac12\norm{X(t,\cdot,u(t,\cdot))}_{L^2}^2\Big)\dd t+\Psi(u(T)),
\]
with $\ell$ continuous and $\Psi$ continuous on $C^1(M,N)$; typical choices are $\Psi=E$ (minimal terminal energy) and $\Psi(u)=\norm{d_N(u,u_{\mathrm{target}})}_{L^2}^2$. The second is Lipschitz with respect to the uniform distance and is covered by Corollary~\ref{cor:hm-lip} below. The first is not, because it involves derivatives of $u$.

\begin{theorem}[Existence of an optimal feedback field]\label{thm:hm-opt}
Assume $K_N\le0$. For every smooth $u_0$, $J(u_0;\cdot)$ attains its minimum on $\mathcal X_\rho$.
\end{theorem}

\begin{proof}
By Theorem~\ref{thm:ces}, the solutions $u^X$ with $X\in\mathcal X_\rho$ satisfy $C^{2+\beta,1+\beta/2}([0,T]\times M)$ bounds uniform in $X$. Let $(X_n)$ be a minimising sequence. Passing to a subsequence, $X_n\to X^*$ in $C^k$ with $X^*\in\mathcal X_\rho$, and $u^{X_n}\to u$ in $C^{2,1}$. The limit $u$ solves \eqref{eq:chmf} with $X^*$, so $u=u^{X^*}$ by uniqueness. The cost is continuous along this convergence, so $X^*$ is a minimiser.
\end{proof}

\subsection{A controlled Hartman contraction and the value function}
Let $\widetilde N$ be the universal cover of $N$. Since $K_N\le0$, $\widetilde N$ is a Cartan--Hadamard manifold, and for homotopic maps the distance ${\mathsf d}(x,t)=d_{\widetilde N}(\tilde u_1(x,t),\tilde u_2(x,t))$ between suitable lifts is well defined. Hartman \cite{hartman} showed that $(\pd_t-\Delta){\mathsf d}\le0$ in the barrier sense for two solutions of \eqref{eq:hmf}; see also \cite[\S3.4]{jost}.

\begin{proposition}[Controlled Hartman contraction]\label{prop:hartman}
Let $K_N\le0$, let $X\in\mathcal X^{k,\beta}$, and set $L_X=\sup|\nabla^NX|$. If $u_1$ and $u_2$ solve \eqref{eq:chmf} with the same $X$ and homotopic initial data, then
\[
\sup_M{\mathsf d}(\cdot,t)\le e^{L_Xt}\sup_M{\mathsf d}(\cdot,0).
\]
\end{proposition}

\begin{proof}
Lift $X$ to $\widetilde N$. Where ${\mathsf d}>0$, let $\gamma:[0,1]\to\widetilde N$ be the geodesic from $\tilde u_2$ to $\tilde u_1$, with velocity $T_\gamma$, so that $|T_\gamma|={\mathsf d}$. Hartman's computation shows that the contribution of the tension fields is at most $\Delta{\mathsf d}$, by convexity of the distance function on $\widetilde N$. The control contributes, by the first variation formula and $\nabla_{T_\gamma}T_\gamma=0$,
\[
\frac1{\mathsf d}\Big[\ip{T_\gamma}X\Big]_{s=0}^{s=1}=\frac1{\mathsf d}\int_0^1\ip{T_\gamma}{\nabla_{T_\gamma}X}\dd s\le L_X{\mathsf d},
\]
where both endpoints are evaluated at the same source point $x$. Hence $(\pd_t-\Delta){\mathsf d}\le L_X{\mathsf d}$ in the barrier sense, and the maximum principle applied to $e^{-L_Xt}{\mathsf d}$ concludes. Points where ${\mathsf d}=0$ are handled as in \cite{hartman}, by working with $\sqrt{{\mathsf d}^2+\delta^2}$ and letting $\delta\downarrow0$.
\end{proof}

\begin{corollary}\label{cor:hm-lip}
Assume that $\ell(x,\cdot)$ is Lipschitz on $N$ with constant $L_\ell$, uniformly in $x$, and that $\Psi$ is Lipschitz with constant $L_\Psi$ with respect to $d_\infty(u,v)=\sup_Md_{\widetilde N}(\tilde u,\tilde v)$ on a homotopy class. Then for each $X\in\mathcal X_\rho$ the cost is Lipschitz in $u_0$ with respect to $d_\infty$, with constant at most
\[
\big((L_\ell+\rho^2)\Vol(M)\,T+L_\Psi\big)e^{\rho T},
\]
and hence so is the value function $V(u_0)=\inf_{X\in\mathcal X_\rho}J(u_0;X)$ on each homotopy class.
\end{corollary}

\begin{proof}
For $X\in\mathcal X_\rho$, $L_X\le\rho$, so Proposition~\ref{prop:hartman} gives $d_\infty(u_1(t),u_2(t))\le e^{\rho t}d_\infty(u_1(0),u_2(0))$, and $d_N\le d_{\widetilde N}$. The running cost changes by at most $L_\ell\Vol(M)d_\infty$. For the control cost, $\big||X(x,u_1)|^2-|X(x,u_2)|^2\big|\le(|X(x,u_1)|+|X(x,u_2)|)\,\rho\,d_N(u_1,u_2)\le2\rho^2d_N(u_1,u_2)$, where $|X(x,u_1)|$ and $|X(x,u_2)|$ are compared by parallel transport along the minimising geodesic. This contributes $\frac12\cdot2\rho^2\Vol(M)d_\infty$. Integrating in time and adding the terminal term gives the bound, and an infimum of functions with a common Lipschitz constant has the same constant.
\end{proof}

\subsection{Stochastic harmonic map flows}
For $m=1$, so $M=S^1$, the stochastic harmonic map flow $\dd u=\tau(u)\dd t+\sum_jY_j(u)\circ\dd\beta^j$, driven by vector fields $Y_j$ on $N$ and independent Brownian motions $\beta^j$, was constructed by Funaki \cite{funaki}. It describes a Brownian motion on the loop space of $N$ as a gradient flow perturbed by noise. Since $S^1$ is one-dimensional, the energy method together with \eqref{eq:bochner} (now with $\Ric^M=0$) is the natural tool for global solutions when $K_N\le0$, and the control problem of this section has a stochastic analogue with the same feedback class. When the $Y_j$ are Killing fields of $N$, $\nabla^NY_j$ is skew, so the first-variation term $\int\ip{T_\gamma}{\nabla_{T_\gamma}Y_j}$ in the proof of Proposition~\ref{prop:hartman} vanishes, and a formal Stratonovich computation shows that the controlled Hartman contraction holds pathwise for two solutions driven by the same noise. Making this rigorous requires a stochastic barrier argument at points where $\mathsf d$ is not smooth, which we do not carry out. For $m=2$, where the energy is critical, Hocquet \cite{hocquet} showed that noise can create finite-time singularities for maps from a surface into $S^2$. Whether a stochastic Eells--Sampson theorem holds for $m\ge2$ and $K_N\le0$ is therefore open (Open problem~\ref{op:hm}).

\section{The Hermitian Yang--Mills heat flow: decoupling of central controls and noise}\label{sec:hym}
Let $(X,\omega)$ be a compact Kähler manifold of complex dimension $n$ and $E\to X$ a holomorphic vector bundle of rank $r$. For a Hermitian metric $H$ on $E$, let $F_H=\dbar(H^{-1}\pd H)$ be the curvature of the Chern connection and $\Lambda$ contraction with $\omega$. Donaldson's heat flow \cite{donaldson85}, treated in \cite[Ch.~4]{jost}, is
\begin{equation}\label{eq:hym}
H^{-1}\pd_tH=-\big(\ii\Lambda F_H-\lambda\Id\big),
\end{equation}
where $\lambda$ is the topological constant fixed by $\deg E$. Its stationary points are the Hermitian--Einstein metrics. Global existence holds on every compact Kähler manifold \cite{donaldson85}, \cite[\S4.3]{jost}. If $E$ is stable, the flow converges to a Hermitian--Einstein metric: this was proved by Donaldson for curves and projective surfaces \cite{donaldson83,donaldson85} and by Uhlenbeck--Yau and Simpson in general \cite{uhlenbeck-yau,simpson}. We normalise the Laplacian on functions by $\ii\Lambda\pd\dbar f=\kappa\Delta f$ with $\kappa>0$, where $\Delta$ is the negative semidefinite Laplace--Beltrami operator of the Kähler metric. For the flat metric $\frac{\ii}2\sum_j\dd z^j\wedge\dd\bar z^j$ one has $\kappa=\frac12$. Since $\dbar\pd=-\pd\dbar$, this gives $\ii\Lambda\dbar\pd f=-\kappa\Delta f$.

The contractive structure is Donaldson's distance
\[
\sigma(H,K)=\tr(H^{-1}K)+\tr(K^{-1}H)-2r\ge0,
\]
which vanishes if and only if $H=K$. Two solutions of \eqref{eq:hym} satisfy $(\pd_t-\kappa\Delta)\sigma\le0$ \cite{donaldson85}, \cite[Ch.~4]{jost}, so $\sup_X\sigma$ is nonincreasing.

\begin{theorem}[Decoupling of central controls and central noise]\label{thm:hym}
\begin{enumerate}[label=(\alph*)]
\item \emph{Central control.} Let $a$ be a smooth real function on $[0,T]\times X$. The unique smooth solution of the controlled flow
\[
H^{-1}\pd_tH=-\big(\ii\Lambda F_H-\lambda\Id\big)+a\Id,\qquad H(0)=H_0,
\]
is $H=e^fK$, where $K$ solves \eqref{eq:hym} with $K(0)=H_0$ and $f$ solves the scalar heat equation $\pd_tf=\kappa\Delta f+a$, $f(0)=0$.
\item \emph{Central noise.} Let $W$ be a $Q$-Wiener process in $C^\infty(X;\R)$, that is, $Q$ maps into $\bigcap_sH^s(X)$. The Stratonovich equation
\[
H^{-1}\circ\dd H=-\big(\ii\Lambda F_H-\lambda\Id\big)\dd t+\Id\circ\dd W_t,\qquad H(0)=H_0,
\]
has a unique adapted solution with smooth paths, given by $H_t=e^{f_t}K_t$, where $K$ solves \eqref{eq:hym} and $f$ solves the stochastic heat equation $\dd f=\kappa\Delta f\dd t+\dd W$, $f(0)=0$.
\item \emph{Consequences.} In both cases the projective class $[H_t]$ and the trace-free curvature \[\ii\Lambda F_H-\tfrac1r\tr(\ii\Lambda F_H)\Id\] evolve deterministically and are independent of $a$, respectively $W$. Donaldson's distance between two solutions driven by the same central control or noise satisfies $\sigma(H_1,H_2)=\sigma(K_1,K_2)$, so it is nonincreasing. If $E$ is stable, $[H_t]$ converges smoothly to the projective class of the Hermitian--Einstein metric, almost surely in case (b).
\end{enumerate}
\end{theorem}

\begin{proof}
(a) For $H=e^fK$ with $f$ scalar, $H^{-1}\pd H=\pd f\Id+K^{-1}\pd K$. Hence $F_H=F_K+\dbar\pd f\Id$ and $\ii\Lambda F_H=\ii\Lambda F_K-\kappa\Delta f\Id$. Also $H^{-1}\pd_tH=\pd_tf\Id+K^{-1}\pd_tK$. Substituting, the controlled equation holds if and only if
\[
K^{-1}\pd_tK+\ii\Lambda F_K-\lambda\Id=\big(\kappa\Delta f+a-\pd_tf\big)\Id.
\]
This is satisfied when $K$ solves \eqref{eq:hym} and $\pd_tf=\kappa\Delta f+a$. Conversely, if $H$ solves the controlled equation and $f$ is defined by the heat equation, then $K:=e^{-f}H$ solves \eqref{eq:hym} by the same computation. Uniqueness for \eqref{eq:hym} \cite[Ch.~4]{jost} gives (a).

(b) By the assumption on $Q$, the stochastic heat equation has a unique solution $f$ with paths in $C([0,T];C^\infty(X))$. The Stratonovich chain rule makes the computation of (a) valid pathwise, with $\pd_tf\dd t$ replaced by $\circ\dd f$. Since the noise in the equation for $f$ is additive, its Stratonovich and Itô forms coincide. For uniqueness, if $H$ is any adapted solution with smooth paths, then $e^{-f}H$ solves the deterministic equation \eqref{eq:hym} pathwise and is therefore $K$.

(c) The factor $e^f$ is scalar, so it disappears in $[H]$, in the trace-free curvature (since $\Delta f\Id$ is pure trace), and in $\tr(H_1^{-1}H_2)$ and $\tr(H_2^{-1}H_1)$. The convergence statement follows from the deterministic convergence theorems for $K$ \cite{donaldson85,uhlenbeck-yau,simpson}.
\end{proof}

\begin{remark}[Controllability]\label{rem:hym-ctrl}
Theorem~\ref{thm:hym} is an uncontrollability statement. Central controls act only on $\det H$, and only through a scalar heat equation. Any steering of the projective Hermitian--Einstein problem must use trace-free controls $A\in\mathrm{End}_0(E)$ that are $H$-self-adjoint. For two solutions $H_1,H_2$ with such controls $A_1,A_2$, put $h=H_1^{-1}H_2$. The controls add $-A_1h+hA_2$ to $\pd_th$ and $-A_2h^{-1}+h^{-1}A_1$ to $\pd_t(h^{-1})$. Since $h$ is positive and $H_1$-self-adjoint, and $h^{-1}$ is positive and $H_2$-self-adjoint, the added trace terms are bounded by $\delta\tr h$ and $\delta\tr h^{-1}$, where $\delta=\sup_{t,x}\max_i|A_1-A_2|_{H_i}$ (operator norms). With Donaldson's computation for the uncontrolled terms this gives
\[
(\pd_t-\kappa\Delta)\sigma\le\delta(\sigma+2r),\qquad\text{hence}\qquad\sup_X\sigma(t)+2r\le e^{\delta t}\big(\sup_X\sigma(0)+2r\big).
\]
\end{remark}

\section{The Kähler--Ricci flow is a Bellman equation}\label{sec:kr}
Jost derives the complex Monge--Ampère equation of the Calabi conjecture in \cite[\S1.5]{jost} and refers to Yau \cite{yau} and Aubin \cite{aubin} for its solution. Cao \cite{cao85} reproved the Calabi--Yau and Aubin--Yau theorems by the parabolic method, writing the Kähler--Ricci flow as a parabolic complex Monge--Ampère equation for the potential. In this section we show that this parabolic equation is the HJB equation of a stochastic control problem. The representation descends from Gaveau's stochastic-control approach to complex Monge--Ampère equations \cite{gaveau} and from Krylov's theory of concave fully nonlinear equations \cite{krylov}. The form we use, with $\log\det$ and an entropic running cost on a compact Kähler manifold, is adapted to the Kähler--Ricci flow and appears to be new in this setting.

\subsection{Set-up}
Let $(X,\omega_0)$ be a compact Kähler manifold of complex dimension $n$, with $\omega_0=\ii\,g_{0,j\bar k}\dd z^j\wedge\dd\bar z^k$, and let $\vz=\int_X\omega_0^n$. Let $\Omega$ be a smooth positive volume form and put $f_0=\log(\omega_0^n/\Omega)\in C^\infty(X)$. For a smooth real function $\varphi$ with $\omega_\varphi=\omega_0+\ii\pd\dbar\varphi>0$, consider Cao's flow
\begin{equation}\label{eq:cao}
\pd_t\varphi=\log\frac{\omega_\varphi^n}\Omega,\qquad\varphi(0)=\varphi_0.
\end{equation}
Then $\pd_t\omega_\varphi=-\Ric(\omega_\varphi)+\Ric(\Omega)$, where $\Ric(\Omega)=-\ii\pd\dbar\log\Omega$. This is the Kähler--Ricci flow twisted by the closed form $\Ric(\Omega)$, which represents $2\pi c_1(X)$, so the Kähler class is preserved. If $c_1(X)=0$, choose $\Omega=e^F\omega_0^n$ with $\Ric(\omega_0)=\ii\pd\dbar F$; then $\Ric(\Omega)=0$, and \eqref{eq:cao} is the Kähler--Ricci flow $\pd_t\omega=-\Ric(\omega)$. Equation \eqref{eq:cao} has a unique smooth solution for all $t\ge0$ with $\omega_{\varphi(t)}>0$ \cite{cao85}.

At $x\in X$, let $\mathcal P_x$ be the cone of positive definite Hermitian tensors $B=B^{j\bar k}\pd_j\otimes\dbar_k$. For a real $(1,1)$-tensor $M=(M_{j\bar k})$ write $\ip BM=B^{j\bar k}M_{j\bar k}$. Let $\det_{g_0}B$ be the determinant of the endomorphism $B^{j\bar l}g_{0,k\bar l}$, and put
\[
L_B\varphi=\ip B{\pd\dbar\varphi}=B^{j\bar k}\varphi_{j\bar k},\qquad\ell(B,x)=\ip B{g_0}-\log{\det}_{g_0}B-n.
\]
Since $\pd\dbar\varphi$ is a well-defined tensor, $L_B$ is a globally defined real elliptic second-order operator without zeroth-order term, hence the generator of a diffusion on $X$. For $B=g^{-1}$, the inverse of a Kähler metric $g$, $L_B=\Delta_g:=g^{j\bar k}\pd_j\pd_{\bar k}$ is the complex Laplacian of $g$, a fixed constant multiple of its Laplace--Beltrami operator.

\begin{lemma}[Variational formula for $\log\det$]\label{lem:logdet}
For every positive Hermitian $(1,1)$-tensor $M$ at $x$,
\[
\log\frac{\det(M_{j\bar k})}{\det(g_{0,j\bar k})}=\min_{B\in\mathcal P_x}\Big\{\ip BM-\log{\det}_{g_0}B-n\Big\},
\]
with unique minimiser $B=M^{-1}$. In particular $\ell(B,x)\ge0$, with equality if and only if $B=g_0^{-1}(x)$. Moreover, $\ell(B,x)$ is the relative entropy $\mathrm{KL}\big(N_{\C}(0,B)\,\|\,N_{\C}(0,g_0^{-1}(x))\big)$ of circular complex Gaussian laws on $T_xX$.
\end{lemma}

\begin{proof}
In coordinates with $g_0(x)=\Id$, identify $B$ and $M$ with positive Hermitian matrices, so that $\ip BM=\tr(BM)$. Let $\mu_1,\dots,\mu_n>0$ be the eigenvalues of $M^{1/2}BM^{1/2}$. Then $\tr(BM)=\sum_i\mu_i$ and $\log\det B=\sum_i\log\mu_i-\log\det M$, so
\[
\tr(BM)-\log\det B=\sum_i(\mu_i-\log\mu_i)+\log\det M\ge n+\log\det M,
\]
since $\mu-\log\mu\ge1$ with equality if and only if $\mu=1$. Equality holds if and only if $M^{1/2}BM^{1/2}=\Id$, that is, $B=M^{-1}$. Taking $M=g_0$ gives the statement about $\ell$. The relative entropy of circular complex Gaussians is $\tr(\Sigma_0^{-1}\Sigma_1)-n-\log\det(\Sigma_0^{-1}\Sigma_1)$, which equals $\ell$ for $\Sigma_1=B$ and $\Sigma_0=g_0^{-1}$.
\end{proof}

Applying Lemma~\ref{lem:logdet} with $M=g_0+\pd\dbar\varphi$, so that $\ip BM=L_B\varphi+\ip B{g_0}$, equation \eqref{eq:cao} becomes
\begin{equation}\label{eq:bellman}
\pd_t\varphi=\min_{B\in\mathcal P_x}\big\{L_B\varphi+\ell(B,x)\big\}+f_0(x).
\end{equation}
This is a parabolic Bellman equation: the control is the diffusion matrix of a diffusion on $X$, and the running cost is the entropic cost $\ell+f_0$. Equation \eqref{eq:bellman} holds only on the Kähler cone $\{\omega_\varphi>0\}$; if $\omega_\varphi$ is not positive, the infimum is $-\infty$. Cao's theorem guarantees that positivity is preserved.

\subsection{Admissible controls}
\begin{definition}\label{def:admissible}
Fix $x\in X$ and a horizon $t>0$. An \emph{admissible control system} consists of a filtered probability space, a continuous adapted $X$-valued process $(X_s)_{0\le s\le t}$ with $X_0=x$, and a progressively measurable process $(B_s)$ with $B_s\in\mathcal P_{X_s}$ and $\lambda g_0^{-1}\le B_s\le\Lambda g_0^{-1}$ for some constants $0<\lambda\le\Lambda$ (depending on the system), such that for every $u\in C^{1,2}([0,t]\times X)$ the process $u(s,X_s)-\int_0^s(\pd_ru+L_{B_r}u)(r,X_r)\dd r$ is a martingale. Admissible control systems on $[0,\infty)$ are defined in the same way.
\end{definition}

For a smooth Markov feedback $B(s,y)$ with values in a compact subset of $\mathcal P$, the martingale problem is well posed \cite{stroock-varadhan}, so such feedbacks define admissible control systems.

\subsection{Stochastic control representation of the Kähler--Ricci flow}
\begin{theorem}[Cao's flow as a value function]\label{thm:cao}
Let $\varphi$ be the smooth solution of \eqref{eq:cao}. Then for every $t>0$ and $x\in X$,
\begin{equation}\label{eq:cao-value}
\varphi(t,x)=\min\E\Big[\varphi_0(X_t)+\int_0^t\big(\ell(B_s,X_s)+f_0(X_s)\big)\dd s\Big],
\end{equation}
where the minimum is over all admissible control systems. The minimum is attained by the Markov feedback
\[
B^*(s,y)=g_{\varphi(t-s)}^{-1}(y),\qquad0\le s\le t.
\]
Under this feedback, $X$ is the diffusion generated by $\Delta_{g_{\varphi(t-s)}}$: Brownian motion of the time-reversed (twisted) Kähler--Ricci flow, up to the constant normalisation of $\Delta_g$.
\end{theorem}

\begin{proof}
Fix an admissible system and let $u(s,y)=\varphi(t-s,y)$, which is smooth on $[0,t]\times X$. By the martingale property,
\[
\E\varphi_0(X_t)-\varphi(t,x)=\E\int_0^t\big(-\pd_t\varphi(t-s,X_s)+L_{B_s}\varphi(t-s,X_s)\big)\dd s.
\]
By \eqref{eq:bellman}, $\pd_t\varphi\le L_B\varphi+\ell(B,\cdot)+f_0$ for every $B\in\mathcal P$, so the integrand is at least $-\ell(B_s,X_s)-f_0(X_s)$, and
\[
\varphi(t,x)\le\E\Big[\varphi_0(X_t)+\int_0^t\big(\ell(B_s,X_s)+f_0(X_s)\big)\dd s\Big].
\]
For the feedback $B^*$ the inequality is an equality at every point, by Lemma~\ref{lem:logdet}. $B^*$ is smooth, and since the metrics $\omega_{\varphi(s)}$, $0\le s\le t$, are uniformly equivalent to $\omega_0$ on the compact interval, it takes values in a set $\lambda g_0^{-1}\le B\le\Lambda g_0^{-1}$. Thus $B^*$ is admissible and attains the minimum.
\end{proof}

The proof is Carathéodory's verification argument, equivalently the classical verification theorem of stochastic control \cite[Ch.~IV]{fleming-soner}. It uses the concavity of $\log\det$ through Lemma~\ref{lem:logdet}.

\begin{corollary}[A priori bounds from the control representation]\label{cor:cao-bounds}
For all $t\ge0$ and $x\in X$,
\[
\min\varphi_0+t\min f_0\le\varphi(t,x)\le\E_x\varphi_0(X^0_t)+\int_0^t\E_xf_0(X^0_s)\dd s,
\]
where $X^0$ is the Brownian motion of $\omega_0$, generated by $\Delta_{g_0}$. In particular $\limsup_{t\to\infty}\varphi(t,x)/t\le\int_Xf_0\,\omega_0^n/\vz$.
\end{corollary}

\begin{proof}
The lower bound holds because $\ell\ge0$. For the upper bound take $B\equiv g_0^{-1}$, for which $\ell=0$. The limit statement follows from the ergodic theorem for Brownian motion on the compact Kähler manifold $(X,\omega_0)$, whose invariant law is $\omega_0^n/\vz$.
\end{proof}

By Jensen's inequality, $\int f_0\,\omega_0^n/\vz=-\int\log(\Omega/\omega_0^n)\,\omega_0^n/\vz\ge-\log\big(\int\Omega/\vz\big)=\lambda_*$, the ergodic constant of Theorem~\ref{thm:cy} below. So the bound of Corollary~\ref{cor:cao-bounds} is consistent with the growth rate $\lambda_*$: the uncontrolled diffusion pays at least the optimal long-run cost.

\subsection{The Calabi--Yau theorem as an ergodic control problem}
Let $\lambda_*=\log(\vz/\int_X\Omega)$. Yau's theorem \cite{yau} provides a smooth $\chi$, unique up to an additive constant, with $\omega_\chi>0$ and $\omega_\chi^n=e^{\lambda_*}\Omega$. By Lemma~\ref{lem:logdet}, this is equivalent to the ergodic Bellman equation
\begin{equation}\label{eq:ergodic}
\lambda=\min_{B\in\mathcal P_x}\big\{L_B\chi+\ell(B,x)\big\}+f_0(x)\qquad\text{on }X,
\end{equation}
with $\lambda=\lambda_*$.

\begin{theorem}[Calabi--Yau metrics are optimal ergodic controls]\label{thm:cy}
\begin{enumerate}[label=(\alph*)]
\item For every admissible control system on $[0,\infty)$, with arbitrary initial point,
\[
\liminf_{T\to\infty}\frac1T\E\int_0^T\big(\ell(B_s,X_s)+f_0(X_s)\big)\dd s\ge\lambda_*.
\]
\item Equality holds, with a limit, for the stationary feedback $B^*=g_\chi^{-1}$. The optimal state process is Brownian motion of the Calabi--Yau metric $\omega_\chi$. It is ergodic with invariant law $\omega_\chi^n/\vz$.
\item If $(\lambda,\chi')$ is any smooth solution of \eqref{eq:ergodic} with $\omega_{\chi'}>0$, then $\lambda=\lambda_*$ and $\omega_{\chi'}=\omega_\chi$.
\end{enumerate}
Thus Yau's solution of the Calabi conjecture is equivalent to the solvability of the ergodic Bellman equation \eqref{eq:ergodic} in the Kähler cone. The Ricci-flat metric (when $c_1(X)=0$) is the optimal stationary control, and $\lambda_*$ is the optimal long-run average entropic cost.
\end{theorem}

\begin{proof}
(a) For an admissible system, the martingale property and \eqref{eq:ergodic} give
\[
\E\chi(X_T)-\chi(X_0)=\E\int_0^TL_{B_s}\chi(X_s)\dd s\ge\E\int_0^T\big(\lambda_*-\ell(B_s,X_s)-f_0(X_s)\big)\dd s.
\]
Divide by $T$ and use $|\E\chi(X_T)-\chi(X_0)|\le2\norm\chi_\infty$.

(b) For $B^*$ the inequality is an equality, so the long-run average equals $\lambda_*$. The generator $\Delta_{g_\chi}$ is symmetric with respect to $\omega_\chi^n$, because $\omega_\chi$ is Kähler, and elliptic on a compact manifold, so the diffusion is ergodic with unique invariant law $\omega_\chi^n/\vz$.

(c) Equation \eqref{eq:ergodic} for $\chi'$ reads $\omega_{\chi'}^n=e^\lambda\Omega$. Integrating over $X$ gives $\vz=e^\lambda\int\Omega$, so $\lambda=\lambda_*$. Alternatively, by (a) and (b) applied to $\chi'$, $\lambda$ equals the optimal ergodic cost, which does not depend on the solution. Calabi's uniqueness theorem then gives $\omega_{\chi'}=\omega_\chi$.
\end{proof}

\begin{remark}[Consistency and the turnpike property]\label{rem:turnpike}
For $B^*=g_\chi^{-1}$, the running cost is $\ell(B^*)+f_0=\tr_{\omega_\chi}\omega_0-n+\lambda_*$. Since $\tr_{\omega_\chi}\omega_0=n-\Delta_{g_\chi}\chi$, its average against $\omega_\chi^n/\vz$ is $\lambda_*$, in agreement with Theorem~\ref{thm:cy}. Cao's convergence theorem \cite{cao85}, which says that $\pd_t\varphi\to\lambda_*$ and that $\varphi(t)-\lambda_*t$ converges smoothly, after normalisation by a constant, to a solution of \eqref{eq:ergodic}, states that finite-horizon value functions converge to the ergodic value function, which is a turnpike property.
\end{remark}

\subsection{The Aubin--Yau theorem as a discounted control problem}
Assume $c_1(X)<0$ and $\omega_0\in-2\pi c_1(X)$, with the normalisation $\Ric(\omega)\in2\pi c_1(X)$. Then $\Ric(\omega_0)=-\omega_0+\ii\pd\dbar F$ for some smooth $F$. Since $\Ric(\omega_\varphi)=\Ric(\omega_0)-\ii\pd\dbar\log(\omega_\varphi^n/\omega_0^n)$,
\[
\Ric(\omega_\varphi)=-\omega_\varphi\iff\ii\pd\dbar\Big(\log\frac{\omega_\varphi^n}{e^F\omega_0^n}-\varphi\Big)=0\iff\log\frac{\omega_\varphi^n}{e^F\omega_0^n}=\varphi+c.
\]
Replacing $\varphi$ by $\varphi+c$ leaves $\omega_\varphi$ unchanged and removes the constant, so we may take $c=0$. With $\Omega=e^F\omega_0^n$ and $f_0=-F$, Lemma~\ref{lem:logdet} turns the Kähler--Einstein equation into the discounted Bellman equation
\begin{equation}\label{eq:discounted}
\varphi=\min_{B\in\mathcal P_x}\big\{L_B\varphi+\ell(B,x)\big\}+f_0(x).
\end{equation}

\begin{theorem}[Kähler--Einstein potentials as discounted value functions]\label{thm:ke}
Let $\varphi$ be any smooth solution of \eqref{eq:discounted} with $\omega_\varphi>0$; one exists by Aubin and Yau \cite{aubin,yau}. Then
\[
\varphi(x)=\min\E\int_0^\infty e^{-s}\big(\ell(B_s,X_s)+f_0(X_s)\big)\dd s,
\]
the minimum being over admissible control systems on $[0,\infty)$ started at $x$, and it is attained by $B^*=g_\varphi^{-1}$. The optimal state process is Brownian motion of the Kähler--Einstein metric. In particular, smooth Kähler--Einstein potentials are unique, since each equals the value function.
\end{theorem}

\begin{proof}
For an admissible system and $S>0$, Itô's formula for $e^{-s}\varphi(X_s)$ and the martingale property give
\[
\E e^{-S}\varphi(X_S)-\varphi(x)=\E\int_0^Se^{-s}\big(L_{B_s}\varphi-\varphi\big)(X_s)\dd s.
\]
By \eqref{eq:discounted}, $L_B\varphi-\varphi\ge-\ell(B,\cdot)-f_0$, so
\[
\varphi(x)\le\E e^{-S}\varphi(X_S)+\E\int_0^Se^{-s}\big(\ell(B_s,X_s)+f_0(X_s)\big)\dd s.
\]
Let $S\to\infty$: $\varphi$ and $f_0$ are bounded, and $\ell\ge0$ allows monotone convergence. This gives $\varphi(x)\le J(B)$, with equality for $B^*$ by Lemma~\ref{lem:logdet}. The value function does not depend on the choice of solution, which gives uniqueness.
\end{proof}

\begin{remark}\label{rem:fano}
The normalised Kähler--Ricci flow $\pd_t\varphi=\log(\omega_\varphi^n/\Omega)-\varphi$, used by Cao for $c_1<0$, is likewise the finite-horizon discounted Bellman equation, and Cao's convergence theorem becomes the convergence of finite-horizon discounted values to the infinite-horizon value. For Fano manifolds ($c_1>0$) the sign of the discount is reversed: the Kähler--Einstein equation $\Ric(\omega_\varphi)=\omega_\varphi$ becomes \eqref{eq:discounted} with $\varphi$ replaced by $-\varphi$ on the left, a ``negative discount''. The representation then fails in general, in accordance with the known obstructions to Kähler--Einstein metrics; see Open problem~\ref{op:fano}.
\end{remark}

\section{The Ricci flow and the Hamilton--Perelman programme}\label{sec:ricci}
We follow the exposition of Cao and Zhu \cite{cao-zhu} and refer to \cite{morgan-tian,kleiner-lott08} for alternative accounts. Let $M$ be a closed $n$-manifold. Hamilton's Ricci flow \cite{hamilton82} is
\begin{equation}\label{eq:rf}
\pd_tg=-2\Ric(g),\qquad g(0)=g_0.
\end{equation}
Because of diffeomorphism invariance, \eqref{eq:rf} is only weakly parabolic, and DeTurck \cite{deturck} replaced it by the strictly parabolic Ricci--DeTurck flow
\begin{equation}\label{eq:rdt}
\pd_tg=-2\Ric(g)+\mathcal L_{\mathsf Z(g)}g,\qquad \mathsf Z^k=g^{ij}\big(\Gamma^k_{ij}(g)-\Gamma^k_{ij}(\hat g)\big),
\end{equation}
with a fixed background metric $\hat g$. Solutions of \eqref{eq:rf} and \eqref{eq:rdt} correspond through the diffeomorphisms generated by $-\mathsf Z$ \cite[\S1.2]{cao-zhu}.

\subsection{Controlled Ricci--DeTurck flow}
Let $\alpha$ be a time-dependent symmetric $2$-tensor field, regarded as a control, and consider
\begin{equation}\label{eq:crdt}
\pd_tg=-2\Ric(g)+\mathcal L_{\mathsf Z(g)}g+\alpha,\qquad g(0)=g_0.
\end{equation}
For $\rho>0$, $k\ge0$ and $\beta\in(0,1)$ let $\mathcal A_\rho=\{\alpha:\norm\alpha_{C^{k+\beta,(k+\beta)/2}([0,T]\times M)}\le\rho\}$.

\begin{theorem}[Controlled Ricci--DeTurck flow]\label{thm:crdt}
Let $g_0$ be smooth. There is $T_0=T_0(g_0,\rho,k,\beta)\in(0,T]$ such that:
\begin{enumerate}[label=(\alph*)]
\item for every $\alpha\in\mathcal A_\rho$, \eqref{eq:crdt} has a unique solution $g^\alpha\in C^{k+2+\beta,(k+2+\beta)/2}([0,T_0]\times M)$, with norm bounded independently of $\alpha\in\mathcal A_\rho$;
\item the map $\alpha\mapsto g^\alpha$ is continuous from $\mathcal A_\rho$, with the $C^{k+\beta',(k+\beta')/2}$ topology for some $\beta'<\beta$, to $C^{k+2,(k+2)/2}$;
\item for any cost $J(\alpha)=\int_0^{T_0}\mathcal C(g^\alpha(t),\alpha(t))\dd t+\Psi(g^\alpha(T_0))$ with $\mathcal C$ and $\Psi$ continuous in the $C^2$ topology on metrics (and $\mathcal C$ continuous in $\alpha$ in $C^0$), an optimal control $\alpha^*\in\mathcal A_\rho$ exists.
\end{enumerate}
\end{theorem}

\begin{proof}[Proof outline]
Equation \eqref{eq:crdt} is a quasilinear, strictly parabolic second-order system for $g$, since its principal symbol is that of $g^{ij}\pd_i\pd_j$ acting on symmetric tensors \cite{deturck}, perturbed by a zeroth-order Hölder inhomogeneity. The standard quasilinear parabolic theory in Hölder spaces (linearisation, Schauder estimates and a contraction argument) gives (a). The existence time depends only on $\norm{g_0}_{C^{k+2+\beta}}$, a lower bound for $g_0$, and $\rho$. For (b), uniform bounds and the Arzelà--Ascoli theorem give subsequential limits, and uniqueness identifies them. For (c), $\mathcal A_\rho$ is compact in the weaker Hölder topology by the Arzelà--Ascoli theorem, and $J$ is continuous on it by (b).
\end{proof}

\begin{remark}[Gauge]\label{rem:gauge}
A control of the form $\alpha=\mathcal L_Yg$ is pure gauge: it is absorbed by a diffeomorphism and does not change the geometry. The geometrically meaningful controls live in the quotient of symmetric tensors by $\{\mathcal L_Yg\}$, that is, in the divergence-free (transverse) symmetric tensors with respect to $g$. This mirrors the role of gauge in the control of Yang--Mills fields.
\end{remark}

\begin{remark}[Steering Perelman's $\mathcal F$-functional: a dissipation identity]\label{rem:passivity}
For $\mathcal F(g,f)=\int_M(R+|\nabla f|^2)e^{-f}\dd V$, Perelman \cite{perelman1} showed that under the coupled flow $\pd_tg=-2(\Ric+\nabla^2f)$, with $f$ evolving so as to keep $e^{-f}\dd V$ fixed, $\frac{\dd}{\dd t}\mathcal F=2\int|\Ric+\nabla^2f|^2e^{-f}\dd V$. The first variation formula \cite[\S1.5]{cao-zhu}, $\delta\mathcal F=-\int\ip{\delta g}{\Ric+\nabla^2f}e^{-f}\dd V$ when $e^{-f}\dd V$ is held fixed, shows that if the control $\alpha$ is added to the metric equation, again with $e^{-f}\dd V$ fixed, then
\[
\frac{\dd}{\dd t}\mathcal F=2\int_M|\Ric+\nabla^2f|^2e^{-f}\dd V-\int_M\ip\alpha{\Ric+\nabla^2f}e^{-f}\dd V.
\]
In the language of dissipative systems, $-\mathcal F$ plays the role of a storage function, the pairing $\ip\alpha{\Ric+\nabla^2f}$ in $L^2(e^{-f}\dd V)$ that of the supply rate and $2\norm{\Ric+\nabla^2f}^2$ that of the dissipation. Since $\mathcal F$ is bounded below by Perelman's $\lambda$-invariant but $-\mathcal F$ need not be bounded below, this is a dissipation identity rather than passivity in the strict sense.
\end{remark}

\subsection{Surfaces: the Ricci flow as an \texorpdfstring{$\dot H^{-1}$}{H-1}-gradient flow of entropy}\label{sec:surfaces}
Let $\dim M=2$ and write $g(t)=v(t)g_0$ with $v>0$. Since $\Ric=Kg$ and $K_{vg_0}=v^{-1}(K_0-\frac12\Delta_0\log v)$, \eqref{eq:rf} becomes the logarithmic fast-diffusion equation
\begin{equation}\label{eq:logfd}
\pd_tv=\Delta_0\log v-2K_0.
\end{equation}
Let $A_0$ be the area of $(M,g_0)$. By the Gauss--Bonnet theorem, $\int v(t)\dd A_0=\int v(0)\dd A_0-4\pi\chi(M)t$. Let $\dot H^{-1}$ be the dual of the mean-zero subspace $\dot H^1(M,g_0)$, with $\norm w_{-1}^2=\ip{(-\Delta_0)^{-1}w}w$ for mean-zero $w$. Choose $\psi_0$ with $\Delta_0\psi_0=-2(K_0-\bar K_0)$, where $\bar K_0=2\pi\chi(M)/A_0$. Part (a) of the following proposition is an instance of Brezis's $H^{-1}$ gradient structure for filtration equations $\pd_tv=\Delta\phi(v)$ \cite{brezis71}, here with $\phi=\log$; parts (b) and (c) are the consequences we use.

\begin{proposition}[Entropy gradient structure and $\dot H^{-1}$-contraction]\label{prop:surf}
\begin{enumerate}[label=(\alph*)]
\item Let $\bar v$ denote the mean of $v$. Then \eqref{eq:logfd} splits into the equation $\bar v'=-2\bar K_0$ for the mean and
\[
\pd_t(v-\bar v)=-\nabla_{\dot H^{-1}}\mathcal S(v)
\]
for the fluctuation, where $\mathcal S(v)=\int_M(v\log v-v+\psi_0v)\dd A_0$. So the Ricci flow on surfaces is the $\dot H^{-1}$-gradient flow of the Boltzmann entropy of $g$ relative to $g_0$, plus a linear potential, on the affine hyperplane of prescribed area.
\item For two smooth positive solutions $v_1,v_2$ with equal initial area,
\[
\frac{\dd}{\dd t}\norm{v_1-v_2}_{-1}^2=-2\int_M(\log v_1-\log v_2)(v_1-v_2)\dd A_0\le0.
\]
\item For the controlled flow $\pd_tv=\Delta_0\log v-2K_0+a$ with mean-zero (area-neutral) conformal controls $a\in L^1(0,T;\dot H^{-1})$, two smooth positive solutions with equal initial area satisfy
\[
\norm{v_1(t)-v_2(t)}_{-1}\le\norm{v_1(0)-v_2(0)}_{-1}+\int_0^t\norm{a_1-a_2}_{-1}\dd s.
\]
Consequently, along smooth solutions, value functions with $\dot H^{-1}$-Lipschitz costs are $\dot H^{-1}$-Lipschitz on each area level, with the constant of Theorem~\ref{thm:dpp}(a).
\end{enumerate}
\end{proposition}

\begin{proof}
(a) The $\dot H^{-1}$-gradient of a functional $\mathcal S$ at $v$ is $-\Delta_0\frac{\delta\mathcal S}{\delta v}$, because $\ip{-\Delta_0\zeta}w_{-1}=\ip\zeta w$ for mean-zero $w$. With $\frac{\delta\mathcal S}{\delta v}=\log v+\psi_0$ we get $-\nabla_{\dot H^{-1}}\mathcal S=\Delta_0\log v+\Delta_0\psi_0=\Delta_0\log v-2(K_0-\bar K_0)$, which has mean zero. Comparing with \eqref{eq:logfd} gives the splitting.

(b) Here $w=v_1-v_2$ has mean zero for all $t$, and $\pd_tw=\Delta_0(\log v_1-\log v_2)$. Hence
\[
\frac{\dd}{\dd t}\ip{(-\Delta_0)^{-1}w}w=2\ip{(-\Delta_0)^{-1}w}{\Delta_0(\log v_1-\log v_2)}=-2\ip w{\log v_1-\log v_2},
\]
which is nonpositive because $\log$ is increasing.

(c) Add $2\ip{(-\Delta_0)^{-1}w}{a_1-a_2}\le2\norm w_{-1}\norm{a_1-a_2}_{-1}$ to the computation in (b), and argue as in the proof of \eqref{eq:contract}. The Lipschitz statement follows as in Theorem~\ref{thm:dpp}(a).
\end{proof}

\begin{remark}\label{rem:surf}
For $M=S^2$, Hamilton \cite{hamilton88} and Chow \cite{chow91} proved that the normalised flow converges to a round metric; see \cite{clt} for the logical independence from uniformisation. Proposition~\ref{prop:surf} places \eqref{eq:logfd} inside the monotone-operator framework for (stochastic) fast diffusion of Barbu, Da Prato and Röckner \cite{bdr}, at the logarithmic endpoint of the fast-diffusion range. Spatially inhomogeneous noise makes positivity of $v$ delicate. The stochastic Ricci flow on surfaces of Dubédat and Shen \cite{dubedat-shen}, with Liouville-type invariant measures, is a different, renormalised approach.
\end{remark}

\subsection{Perelman's reduced length is an optimal control value function}\label{sec:L}
Let $g(\tau)$, $\tau\in[0,\bar T]$, be a smooth solution of the backward Ricci flow $\pd_\tau g=2\Ric(g)$ on a closed manifold $M$. Here $\tau$ is reversed time. Fix $p\in M$. Perelman's $\mathcal L$-length of a piecewise $C^1$ curve $\gamma:[0,\bar\tau]\to M$ with $\gamma(0)=p$ is
\[
\mathcal L(\gamma)=\int_0^{\bar\tau}\sqrt\tau\big(R(\gamma(\tau),\tau)+|\dot\gamma(\tau)|^2_{g(\tau)}\big)\dd\tau,
\]
and the reduced length is $L(q,\bar\tau)=\inf\{\mathcal L(\gamma):\gamma(\bar\tau)=q\}$ \cite{perelman1}, \cite[\S3.2]{cao-zhu}. The weight $\sqrt\tau$ makes the problem degenerate at $\tau=0$. The substitution $s=\sqrt\tau$ removes the degeneracy: with $x(s)=\gamma(s^2)$ we have $\dd\tau=2s\dd s$ and $\dot\gamma=x'/(2s)$, so
\begin{equation}\label{eq:Lreg}
\mathcal L(\gamma)=\int_0^{\sqrt{\bar\tau}}\Big(\frac12|x'(s)|^2_{g(s^2)}+2s^2R(x(s),s^2)\Big)\dd s.
\end{equation}
This is a regular Bolza problem on the compact manifold $M$. The dynamics are $x'=\beta$ with control $\beta\in T_xM$, and the Lagrangian $\Lambda(x,\beta,s)=\frac12|\beta|^2_{g(s^2)}+2s^2R(x,s^2)$ is smooth on $TM\times[0,\sqrt{\bar T}]$ and uniformly convex in $\beta$. In mechanical terms, $\Lambda$ is a time-dependent natural Lagrangian with kinetic energy $\frac12|\beta|^2_{g(s^2)}$ and potential energy $-2s^2R$.

\begin{theorem}[Reduced length as a viscosity solution]\label{thm:lvisc}
Let $\hpf(q,s)=L(q,s^2)$. Then:
\begin{enumerate}[label=(\alph*)]
\item For each $(q,s)$ with $s>0$, minimisers of \eqref{eq:Lreg} exist. They are smooth and solve the Euler--Lagrange equation, which in the variable $\tau$ is Perelman's $\mathcal L$-geodesic equation.
\item $\hpf$ is locally Lipschitz on $M\times(0,\sqrt{\bar T}]$ and locally semiconcave in $q$, and it is a viscosity solution of
\begin{equation}\label{eq:HJW}
\pd_s\hpf+\frac12|\nabla\hpf|^2_{g(s^2)}=2s^2R(q,s^2).
\end{equation}
Equivalently, $L$ is a viscosity solution of
\begin{equation}\label{eq:HJL}
\pd_\tau L+\frac{|\nabla L|^2_{g(\tau)}}{4\sqrt\tau}=\sqrt\tau R\qquad\text{on }M\times(0,\bar T).
\end{equation}
\item $\hpf(\cdot,s)$ is differentiable at $q$ if and only if the minimising $\mathcal L$-geodesic to $(q,s)$ is unique; $\hpf$ is smooth near $(q,s)$ if, in addition, $q$ is not $\mathcal L$-conjugate to $p$ along it. At such points \eqref{eq:HJL} holds classically and agrees with Perelman's first variation formulas.
\item For $0<s_0<\sqrt{\bar T}$, $\hpf$ is the unique viscosity solution of \eqref{eq:HJW} on $M\times(s_0,\sqrt{\bar T}]$ with initial datum $\hpf(\cdot,s_0)$.
\end{enumerate}
\end{theorem}

\begin{proof}
(a) $M$ is compact and $\Lambda$ is smooth, superlinear and convex in $\beta$, so Tonelli's theorem gives absolutely continuous minimisers. Their regularity follows from the Euler--Lagrange equation by the standard bootstrap \cite[Ch.~6]{cannarsa-sinestrari}. In the variable $\tau$ the Euler--Lagrange equation is the $\mathcal L$-geodesic equation $\nabla_{\dot\gamma}\dot\gamma-\frac12\nabla R+\frac1{2\tau}\dot\gamma+2\Ric(\dot\gamma,\cdot)=0$ of \cite[\S3.2]{cao-zhu}.

(b) The Hamiltonian dual to $\Lambda$ is $\mathcal H(x,p,s)=\sup_\beta\{\ip p\beta-\Lambda\}=\frac12|p|^2_{g(s^2)}-2s^2R$. The dynamic programming principle
\[
\hpf(q,s)=\min_{x(\cdot)}\Big\{\hpf(x(s'),s')+\int_{s'}^s\Lambda(x,x',r)\dd r:x(s)=q\Big\},\qquad0<s'<s,
\]
holds by concatenation of curves. Lipschitz continuity, semiconcavity, and the viscosity property of $\hpf$ for $\pd_s\hpf+\mathcal H(q,\nabla\hpf,s)=0$ then follow by the arguments of \cite[Chs.~6--7]{cannarsa-sinestrari} or \cite[Ch.~II]{fleming-soner}. These arguments are local and carry over in charts to time-dependent metrics on a compact manifold, since all constants are uniform on $[s',\sqrt{\bar T}]$. Converting via $\pd_s=2s\pd_\tau$ and $s=\sqrt\tau$ gives \eqref{eq:HJL}.

(c) The first statement is the standard characterisation of differentiability points of value functions of Tonelli problems \cite[Ch.~6]{cannarsa-sinestrari}, and the second is the usual smoothness of value functions away from cut and conjugate points. As a consistency check: at a differentiability point, Perelman's first variation formulas \cite[\S3.2]{cao-zhu} give $\nabla L=2\sqrt\tau X$ and $\pd_\tau L=\sqrt\tau(R-|X|^2)$, where $X=\dot\gamma(\tau)$ for the minimising $\mathcal L$-geodesic. Hence $\pd_\tau L+|\nabla L|^2/(4\sqrt\tau)=\sqrt\tau(R-|X|^2)+\sqrt\tau|X|^2=\sqrt\tau R$, which is \eqref{eq:HJL}.

(d) The Hamiltonian is convex in $p$, continuous, and locally Lipschitz in $(x,s)$ on the compact manifold, so the comparison principle for continuous viscosity solutions of such first-order equations holds \cite[Ch.~II]{fleming-soner}.
\end{proof}

\begin{remark}[What the control viewpoint adds]\label{rem:Lcontrol}
Perelman's inequalities for the reduced distance $\rd=L/(2\sqrt\tau)$ \cite{perelman1}, \cite[\S3.2]{cao-zhu},
\begin{equation}\label{eq:perelman-ineq}
\pd_\tau\rd-\Delta\rd+|\nabla\rd|^2-R+\frac n{2\tau}\ge0,\qquad2\Delta\rd-|\nabla\rd|^2+R+\frac{\rd-n}\tau\le0,
\end{equation}
are second-order statements obtained from the second variation of $\mathcal L$. In the control framework they encode the semiconcavity of the value function $\hpf$, in the spirit of a Hopf--Lax formula with curvature. Theorem~\ref{thm:lvisc} shows that the first-order equation holds globally in the viscosity sense, including on the $\mathcal L$-cut locus. The $\mathcal L$-length is modelled on the action functional underlying the Li--Yau--Hamilton Harnack inequality \cite{hamilton93}. An optimal transport theory for the $\mathcal L$-cost was developed by Topping \cite{topping09}. The corresponding global statement for the second-order inequality is Theorem~\ref{thm:density}(a).
\end{remark}

\subsection{A Feynman--Kac inequality for the reduced density}
Let $u=(4\pi\tau)^{-n/2}e^{-\rd}$. A direct computation gives
\[
(\pd_\tau-\Delta+R)u=-u\Big(\pd_\tau\rd-\Delta\rd+|\nabla\rd|^2-R+\frac n{2\tau}\Big),
\]
so the first inequality in \eqref{eq:perelman-ineq} says that $u$ is a subsolution of the conjugate heat equation, in the barrier (and distributional) sense \cite[\S3.2]{cao-zhu}. Since $\pd_\tau\dd V=R\dd V$, the reduced volume $\widetilde V(\tau)=\int_Mu\dd V_{g(\tau)}$ satisfies
\[
\frac{\dd}{\dd\tau}\widetilde V=\int_M(\pd_\tau u+Ru)\dd V\le\int_M\Delta u\dd V=0,
\]
which is Perelman's monotonicity theorem. Its stochastic counterpart is a Feynman--Kac inequality along Brownian motion of the evolving metric. Arnaudon, Coulibaly and Thalmaier \cite{act} construct, for every smooth family of metrics, the diffusion whose generator at time $r$ is (a constant multiple of) the Laplacian of the metric at time $r$.

\begin{proposition}[Stochastic barrier]\label{prop:barrier}
Fix $0<\tau_0<\tau_1\le\bar T$ and $x\in M$. Let $(Z_r)_{0\le r\le\tau_1-\tau_0}$ be the $g(\tau_1-r)$-Brownian motion started at $x$, that is, the diffusion with generator $\Delta_{g(\tau_1-r)}$. If $u\in C^{2,1}(M\times[\tau_0,\tau_1])$ satisfies $(\pd_\tau-\Delta+R)u\le0$, then
\[
u(x,\tau_1)\le\E_x\Big[u(Z_{\tau_1-\tau_0},\tau_0)\exp\Big(-\int_0^{\tau_1-\tau_0}R(Z_r,\tau_1-r)\dd r\Big)\Big].
\]
\end{proposition}

\begin{proof}
Let $w(y,r)=u(y,\tau_1-r)$ and $\mathcal E_r=\exp\big(-\int_0^rR(Z_q,\tau_1-q)\dd q\big)$. Then $\pd_rw=-\pd_\tau u\ge-\Delta u+Ru$. By Itô's formula for the time-inhomogeneous diffusion \cite{act},
\[
\dd\big(w(Z_r,r)\mathcal E_r\big)=\mathcal E_r\big(\pd_rw+\Delta_{g(\tau_1-r)}w-Rw\big)(Z_r,r)\dd r+\dd M_r\ge\dd M_r,
\]
with $M$ a martingale. Hence $w\mathcal E$ is a submartingale, and comparing its values at $r=0$ and $r=\tau_1-\tau_0$ gives the claim.
\end{proof}

Perelman's density is only locally Lipschitz, so Proposition~\ref{prop:barrier} does not apply to it directly. The next theorem extends the inequality to it by comparison.

\begin{theorem}[Perelman's reduced density]\label{thm:density}
Let $\rd=L/(2\sqrt\tau)$ be the reduced distance from $p$ and $u=(4\pi\tau)^{-n/2}e^{-\rd}$.
\begin{enumerate}[label=(\alph*)]
\item Let $q\in M$ and $0<\tau_*\le\bar T$, let $\phi$ be $C^{2,1}$ near $(q,\tau_*)$, and suppose that $\rd-\phi$ has a local minimum at $(q,\tau_*)$ relative to $\{\tau\le\tau_*\}$. Then, at $(q,\tau_*)$,
\[
\pd_\tau\phi-\Delta\phi+|\nabla\phi|^2-R+\frac n{2\tau}\ge0.
\]
In particular $\rd$ is a viscosity supersolution of the corresponding equation on $M\times(0,\bar T)$.
\item The inequality of Proposition~\ref{prop:barrier} holds for $u$, for all $0<\tau_0<\tau_1\le\bar T$ and $x\in M$.
\item $\widetilde V(\tau)=\int_Mu\dd V_{g(\tau)}$ is nonincreasing on $(0,\bar T]$.
\end{enumerate}
\end{theorem}

\begin{proof}
(a) We may assume $\phi(q,\tau_*)=\rd(q,\tau_*)$. Let $\gamma$ be a minimising $\mathcal L$-geodesic from $p$ to $(q,\tau_*)$, let $X=\dot\gamma(\tau_*)$, and let $\mathcal K=\int_0^{\tau_*}\tau^{3/2}\mathcal H(\dot\gamma)\dd\tau$ be the integral of Hamilton's trace Harnack expression in \cite[\S7]{perelman1}. Below, all quantities are evaluated at $(q,\tau_*)$ and we write $\tau$ for $\tau_*$. Perelman's computations \cite[\S7]{perelman1}, \cite[\S3.2]{cao-zhu} give
\begin{equation}\label{eq:perelman-K}
R+|X|^2=\frac{\rd}{\tau}-\frac{\mathcal K}{\tau^{3/2}}.
\end{equation}
They also provide, for a $g(\tau)$-orthonormal basis $(e_i)$ of $T_qM$, variations of $\gamma$ whose endpoints at time $\tau$ are $\exp_q(re_i)$. The $\mathcal L$-lengths of these curves, divided by $2\sqrt\tau$, are smooth functions $f_i(r)\ge\rd(\exp_q(re_i),\tau)$ with
\[
f_i(0)=\rd(q,\tau),\qquad f_i'(0)=\ip X{e_i},\qquad\sum_if_i''(0)\le-R+\frac n{2\tau}-\frac{\mathcal K}{2\tau^{3/2}}.
\]
Since $\phi(\exp_q(re_i),\tau)\le f_i(r)$ with equality at $r=0$, we get $\nabla\phi=X$ and $\Delta\phi\le\sum_if_i''(0)$. For $\tau'\le\tau$ the restriction of $\gamma$ to $[0,\tau']$ is minimising, so $\rd(\gamma(\tau'),\tau')$ equals its $\mathcal L$-length divided by $2\sqrt{\tau'}$, and its derivative at $\tau'=\tau$ is $\frac12(R+|X|^2)-\rd/(2\tau)$. The function $\phi(\gamma(\tau'),\tau')-\rd(\gamma(\tau'),\tau')$ is nonpositive for $\tau'\le\tau$ and vanishes at $\tau'=\tau$. Hence $\pd_\tau\phi+|X|^2\ge\frac12(R+|X|^2)-\rd/(2\tau)$. Combining these relations,
\[
\pd_\tau\phi-\Delta\phi+|\nabla\phi|^2-R+\frac n{2\tau}\ge\frac12(R+|X|^2)-\frac{\rd}{2\tau}+\frac{\mathcal K}{2\tau^{3/2}}=0
\]
by \eqref{eq:perelman-K}.

(b) Let $h$ solve the linear parabolic equation $\pd_\tau h=\Delta h-Rh$ on $M\times(\tau_0,\tau_1]$ with $h(\cdot,\tau_0)=u(\cdot,\tau_0)$. It is smooth for $\tau>\tau_0$ and continuous on $M\times[\tau_0,\tau_1]$. We claim that $u\le h$. Let $A=1+\sup|R|$ and suppose that $e^{-A(\tau-\tau_0)}(u-h)$ has a positive maximum $m$ over $M\times[\tau_0,\tau_1]$, attained at $(q,\tau_*)$. Then $\tau_*>\tau_0$. The function $\chi=h+me^{A(\tau-\tau_0)}$ satisfies $\chi\ge u$ with equality at $(q,\tau_*)$, so it is positive near that point. Hence $\phi=-\log\chi-\frac n2\log(4\pi\tau)$ satisfies $\phi\le\rd$ for $\tau\le\tau_*$ near $(q,\tau_*)$, with equality there. By (a) and the computation at the beginning of this subsection, $(\pd_\tau-\Delta+R)\chi\le0$ at $(q,\tau_*)$. On the other hand $(\pd_\tau-\Delta+R)\chi=(A+R)me^{A(\tau-\tau_0)}>0$, a contradiction.

The computation in the proof of Proposition~\ref{prop:barrier}, applied to $h$ on $[\tau_0+\delta,\tau_1]$, holds with equality. Letting $\delta\downarrow0$ and using the continuity of $h$,
\[
h(x,\tau_1)=\E_x\Big[u(Z_{\tau_1-\tau_0},\tau_0)\exp\Big(-\int_0^{\tau_1-\tau_0}R(Z_r,\tau_1-r)\dd r\Big)\Big],
\]
and $u(x,\tau_1)\le h(x,\tau_1)$.

(c) Since $\pd_\tau\dd V=R\dd V$, $\int_Mh\dd V_{g(\tau)}$ is constant in $\tau$. Hence
\[
\widetilde V(\tau_1)\le\int_Mh(\cdot,\tau_1)\dd V_{g(\tau_1)}=\int_Mu(\cdot,\tau_0)\dd V_{g(\tau_0)}=\widetilde V(\tau_0).\qedhere
\]
\end{proof}

\begin{remark}\label{rem:barrier}
Part (c) is Perelman's theorem, and part (a) uses his variation formulas. What is added is that the comparison takes place at the level of the density, pointwise in $x$, and is expressed through the Brownian motion of the evolving metric. Related probabilistic and transport descriptions of the Ricci flow are due to Haslhofer and Naber \cite{haslhofer-naber}, McCann and Topping \cite{mccann-topping}, Topping \cite{topping09} and Lott \cite{lott09}.
\end{remark}

\subsection{Stochastic Ricci flow with homothetic noise}\label{sec:homothetic}
We now introduce noise. As in \S\ref{sec:hym}, perturbations along a direction in which the nonlinearity is invariant decouple from the flow. Here this direction is scaling, since $\Ric(cg)=\Ric(g)$ for $c>0$. The reduction below is an instance of the method of Doss \cite{doss} and Sussmann \cite{sussmann}, which solves a stochastic equation pathwise by transforming away the noise. Scale invariance makes the transformed equation the Ricci flow itself, up to a change of time.

Let $\xi_t=\sigma\beta_t+\mu t$, where $\beta$ is a standard real Brownian motion, $\sigma>0$ and $\mu\in\R$. We call
\begin{equation}\label{eq:hrf}
\dd g_t=-2\Ric(g_t)\dd t+g_t\circ\dd\xi_t\qquad\text{(Stratonovich)}
\end{equation}
the \emph{Ricci flow with homothetic noise}: at each instant the metric is randomly and uniformly dilated. Its Itô form is $\dd g=\big(-2\Ric(g)+(\mu+\frac{\sigma^2}2)g\big)\dd t+\sigma g\dd\beta$. Define the random clock
\[
\theta_t=\int_0^te^{-\xi_s}\dd s,\qquad\theta_\infty=\lim_{t\to\infty}\theta_t\in(0,\infty].
\]

\begin{definition}\label{def:hrf-sol}
Let $\zeta$ be a stopping time. An \emph{adapted solution} of \eqref{eq:hrf} on $[0,\zeta)$ is an adapted process with paths in $C([0,\zeta);C^\infty(M;\mathrm{Sym}^2T^*M))$, with values in the Riemannian metrics, such that for every $x\in M$ and every coordinate chart around $x$ the components $g_{ij,t}(x)$ are continuous semimartingales on $[0,\zeta)$ satisfying \eqref{eq:hrf} in Stratonovich form.
\end{definition}

\begin{theorem}[Reduction to the deterministic flow]\label{thm:homothetic}
Let $\tilde g(\theta)$, $\theta\in[0,T^*)$, be a smooth solution of \eqref{eq:rf} on the closed manifold $M$ with $\tilde g(0)=g_0$, where $T^*\le\infty$ is its maximal time. Then:
\begin{enumerate}[label=(\alph*)]
\item The process $g_t=e^{\xi_t}\tilde g(\theta_t)$, defined for $t<\zeta:=\inf\{t:\theta_t\ge T^*\}$, is an adapted solution of \eqref{eq:hrf} on $[0,\zeta)$.
\item It is pathwise unique among such solutions: if $g'$ is another one, then $g'_t=g_t$ for all $t<\zeta$, almost surely.
\item (With surgery.) Let $n=3$, and let $(\tilde g(\theta))_{\theta\ge0}$ be a Ricci flow with surgery in the sense of Perelman \cite{perelman2}, \cite[Ch.~7]{cao-zhu}, with surgery times $0<T_1<T_2<\cdots$, discrete in $[0,\infty)$. Then $g_t=e^{\xi_t}\tilde g(\theta_t)$ solves \eqref{eq:hrf} on each random interval $[\sigma_i,\sigma_{i+1})$, where $\sigma_i=\inf\{t:\theta_t\ge T_i\}$ are stopping times. At $\sigma_i$, $g$ undergoes the surgery of $\tilde g$ at $T_i$, conjugated by the homothety $e^{\xi_{\sigma_i}}$. The topological type of the manifold at time $t$ is that of $\tilde g$ at time $\theta_t$.
\end{enumerate}
\end{theorem}

\begin{proof}
(a) The map $F(\xi,\theta)=e^\xi\tilde g(\theta)$ is smooth on $\R\times[0,T^*)$ with values in $C^\infty(M;\mathrm{Sym}^2)$. The pair $(\xi,\theta)$ is a continuous semimartingale with $\dd\theta_t=e^{-\xi_t}\dd t$. The Stratonovich chain rule, applied componentwise at each point of $M$, gives
\[
\dd g_t=e^{\xi_t}\tilde g(\theta_t)\circ\dd\xi_t+e^{\xi_t}\pd_\theta\tilde g(\theta_t)e^{-\xi_t}\dd t=g_t\circ\dd\xi_t-2\Ric(\tilde g(\theta_t))\dd t.
\]
By scale invariance $\Ric(\tilde g(\theta_t))=\Ric(g_t)$, so \eqref{eq:hrf} holds.

(b) Let $g'$ be an adapted solution. The clock $\theta_t$ is a strictly increasing $C^1$ function of $t$ determined by $\xi$ alone; let $t(\theta)$ be its inverse. Set $\hat g(\theta)=e^{-\xi_{t(\theta)}}g'_{t(\theta)}$. The Stratonovich chain rule gives $\dd(e^{-\xi_t}g'_t)=-e^{-\xi_t}g'_t\circ\dd\xi_t+e^{-\xi_t}\circ\dd g'_t=-2e^{-\xi_t}\Ric(g'_t)\dd t$; the noise terms cancel. This holds almost surely for all $x$ in a countable dense subset of $M$, and then for all $x$ by continuity of both sides. Hence $\pd_\theta\hat g=-2\Ric(\hat g)$ pathwise, again by scale invariance, with $\hat g(0)=g_0$. Uniqueness of smooth solutions of the Ricci flow on closed manifolds \cite[\S1.2]{cao-zhu} gives $\hat g=\tilde g$, that is, $g'=g$.

(c) On each $[T_i,T_{i+1})$, $\tilde g$ is a smooth Ricci flow, so (a) applies on $[\sigma_i,\sigma_{i+1})$. The $\sigma_i$ are hitting times of the continuous adapted process $\theta_t$, hence stopping times. At these times the metric is defined as the image of $\tilde g(T_i)$ under the homothety, which is the stated conjugated surgery.
\end{proof}

\begin{remark}\label{rem:randomsurgery}
In the stochastic flow the surgery scales are random: curvature thresholds of the form $h^{-2}$ for $\tilde g$ become $e^{-\xi}h^{-2}$ for $g$. Theorem~\ref{thm:homothetic}(c) is therefore a theorem about the natural stochastic surgery, the conjugate of Perelman's, and not about surgery performed with deterministic parameters on the noisy flow. The latter is an open problem (Open problem~\ref{op:surgery}). Since Perelman's surgery involves choices, $\tilde g$ in (c) is any fixed Ricci flow with surgery; the canonical flow through singularities of Kleiner--Lott and Bamler--Kleiner \cite{kleiner-lott17,bamler-kleiner} may be used instead, and the same proof applies on its smooth part.
\end{remark}

\begin{theorem}[Extinction for the stochastic flow]\label{thm:extinct}
Let $M$ be a closed, simply connected $3$-manifold with a metric $g_0$. Let $T^*<\infty$ be the extinction time of a Ricci flow with surgery $\tilde g$ starting from $g_0$, which exists by \cite{perelman3,colding-minicozzi}. Let $\zeta=\inf\{t:\theta_t\ge T^*\}$ be the extinction time of the stochastic flow of Theorem~\ref{thm:homothetic}(c).
\begin{enumerate}[label=(\alph*)]
\item If $\mu\le0$, then $\Pb(\zeta<\infty)=1$. In particular this holds for the Itô-driftless flow $\dd g=-2\Ric(g)\dd t+\sigma g\dd\beta$, for which $\mu=-\sigma^2/2$.
\item If $\mu>0$, let $\nu=2\mu/\sigma^2$. Then $\theta_\infty\overset d=\frac2{\sigma^2Z_\nu}$ with $Z_\nu\sim\mathrm{Gamma}(\nu,1)$, and
\[
\Pb(\zeta<\infty)=\Pb(\theta_\infty>T^*)=\frac{\gamma\big(\nu,2/(\sigma^2T^*)\big)}{\Gamma(\nu)},
\]
where $\gamma$ is the lower incomplete Gamma function. On the complementary event $\{\zeta=\infty\}$, the rescaled metric $e^{-\xi_t}g_t$ converges smoothly to $\tilde g(\theta_\infty)$, while the scale $e^{\xi_t}$ tends to infinity: an ``inflationary'' phase that freezes the deterministic flow before extinction.
\item For the round $3$-sphere of radius $r$, $T^*=r^2/4$, so for $\mu>0$,
\[
\Pb(\zeta<\infty)=\frac{\gamma\big(\nu,8/(\sigma^2r^2)\big)}{\Gamma(\nu)}.
\]
\end{enumerate}
On $\{\zeta<\infty\}$ the stochastic flow undergoes finitely many surgeries before extinction, and its topology reproduces Perelman's conclusion that $M\cong S^3$. The Poincaré theorem is an input here, not a consequence.
\end{theorem}

\begin{proof}
(a) If $\mu\le0$, then $-\xi_s=-\sigma\beta_s+|\mu|s$. When $\mu=0$, Brownian motion spends infinite time in $(-\infty,0]$, so $\int_0^\infty e^{-\sigma\beta_s}\dd s=\infty$ almost surely; when $\mu<0$, $-\xi_s\to+\infty$. In both cases $\theta$ reaches $T^*$ in finite time. The Itô-driftless flow has Stratonovich drift $\mu=-\sigma^2/2$.

(b) With $s=cu$ and $c=4/\sigma^2$, Brownian scaling and symmetry give
\[
\theta_\infty=\int_0^\infty e^{-\sigma\beta_s-\mu s}\dd s\overset d=c\int_0^\infty e^{2(B_u-\nu u)}\dd u,\qquad\nu=\frac{\mu c}2=\frac{2\mu}{\sigma^2},
\]
for a standard Brownian motion $B$. Dufresne's identity \cite{dufresne}, \cite{yor} states that $\int_0^\infty e^{2(B_u-\nu u)}\dd u\overset d=1/(2Z_\nu)$ for $\nu>0$. Hence $\theta_\infty\overset d=2/(\sigma^2Z_\nu)$ and $\Pb(\theta_\infty>T^*)=\Pb(Z_\nu<2/(\sigma^2T^*))$. Since $\theta_t<\theta_\infty$ for all $t$, $\{\zeta<\infty\}=\{\theta_\infty>T^*\}$ up to the event $\{\theta_\infty=T^*\}$, which has probability zero. On $\{\theta_\infty<T^*\}$, only finitely many surgeries occur before $\theta_\infty$, and $\theta_\infty$ is almost surely not a surgery time because the surgery times form a countable set and $\theta_\infty$ has a density. Hence $\tilde g(\theta_t)\to\tilde g(\theta_\infty)$ smoothly. Finally $\xi_t\to\infty$ because $\mu>0$.

(c) The round metric of radius $r$ evolves by $\tilde g(\theta)=(r^2-4\theta)g_{S^3}$, since $\Ric(g_{S^3})=2g_{S^3}$, and becomes extinct at $T^*=r^2/4$.

For the final statement, finitely many surgeries occur in $[0,T^*]$ for $\tilde g$ \cite{perelman2}, \cite[Ch.~7]{cao-zhu}, and Theorem~\ref{thm:homothetic}(c) transfers them.
\end{proof}

\begin{theorem}[Large deviations for the extinction time]\label{thm:ldp-ext}
Let $\mu=0$, replace $\sigma$ by $\sqrt\eps\sigma$, and let $\zeta^\eps$ be the extinction time. Then:
\begin{enumerate}[label=(\alph*)]
\item For every $T>0$, the family $(\xi^\eps,\theta^\eps)$ satisfies a large deviation principle in $C([0,T];\R^2)$ with good rate function
\[
I(\xi,\theta)=\frac1{2\sigma^2}\int_0^T\dot\xi^2\dd t\quad\text{if }\xi\in H^1(0,T),\ \xi(0)=0,\ \theta=\int_0^\cdot e^{-\xi},\qquad I=+\infty\text{ otherwise}.
\]
\item For $0<T<T^*$, early extinction has exponentially small probability, with explicit rate
\[
\lim_{\eps\to0}\eps\log\Pb(\zeta^\eps\le T)=-\frac a{\sigma^2T}\Big(\frac a2-\tanh\frac a2\Big),
\]
where $a>0$ is the unique solution of $\sinh(a)/a=T^*/T$. As $T\uparrow T^*$ the rate behaves like $\frac{3(T^*-T)^2}{2\sigma^2T^3}$.
\end{enumerate}
\end{theorem}

\begin{proof}
(a) By Schilder's theorem, $\sqrt\eps\sigma\beta$ satisfies a large deviation principle in $C_0([0,T])$ with rate $\frac1{2\sigma^2}\int\dot\xi^2$. The map $\xi\mapsto(\xi,\int_0^\cdot e^{-\xi})$ is continuous, so the contraction principle applies.

(b) We have $\{\zeta^\eps\le T\}=\{\theta^\eps_T\ge T^*\}$, a closed set whose interior $\{\theta^\eps_T>T^*\}$ has the same infimum of the rate, by continuity in $T^*$ of the value computed below. Hence the limit equals $-\inf\{\frac1{2\sigma^2}\int_0^T\dot\xi^2:\int_0^Te^{-\xi}\ge T^*\}$. Write $y=-\xi$. A minimiser exists by weak lower semicontinuity and the compactness of the embedding $H^1\hookrightarrow C$. Since $T^*>T$, the constraint is active, with a multiplier $\lambda$. The Euler--Lagrange equation and transversality give $\ddot y=-\lambda e^y$ on $(0,T)$, $y(0)=0$, $\dot y(T)=0$. If $\lambda\le0$, then $y$ is convex with $\dot y(T)=0$, so $y\le0$ and $\int_0^Te^y\le T<T^*$, which is impossible. Hence $\lambda>0$. With $Y=y(T)$, the energy identity $\frac12\dot y^2+\lambda e^y=\lambda e^Y$ integrates to
\[
y(t)=Y-2\log\cosh\big(k(T-t)\big),\qquad k=\sqrt{\lambda e^Y/2},\qquad Y=2\log\cosh(kT).
\]
Then $\int_0^Te^y\dd t=e^Y\tanh(kT)/k=\sinh(2kT)/(2k)$. The constraint becomes $\sinh(a)/a=T^*/T$ with $a=2kT$, and $a\mapsto\sinh(a)/a$ is strictly increasing on $(0,\infty)$, so the critical point is unique and is the minimiser. Its cost is
\[
\frac1{2\sigma^2}\int_0^T\dot y^2=\frac{2k^2}{\sigma^2}\int_0^T\tanh^2(ks)\dd s=\frac{2k}{\sigma^2}\big(kT-\tanh(kT)\big)=\frac a{\sigma^2T}\Big(\frac a2-\tanh\frac a2\Big).
\]
As $T\uparrow T^*$, $a^2\sim6(T^*/T-1)$ and $\frac a2-\tanh\frac a2\sim a^3/24$, which gives the stated asymptotics. The same value is obtained from the linearised problem of minimising $\frac1{2\sigma^2}\int\dot y^2$ subject to $\int_0^Ty=T^*-T$.
\end{proof}

\subsection{Surgery as impulse control and finite extinction as Lyapunov stability}\label{sec:impulse}
The Hamilton--Perelman proof has the architecture of a hybrid (impulse) control system in the sense of Bensoussan and Lions \cite{bensoussan-lions}:
\begin{itemize}
\item \emph{State:} a closed, possibly disconnected or empty, Riemannian $3$-manifold $(M_t,g_t)$, modulo isometry.
\item \emph{Continuous dynamics:} the Ricci flow \eqref{eq:rf} on each component.
\item \emph{Intervention region:} the set where the curvature reaches a threshold $h(t)^{-2}$, with $h=h(\delta(t),r(t))$ determined by the canonical neighbourhood scale $r(t)$ and the surgery control parameter $\delta(t)$.
\item \emph{Impulse:} the surgery operator $\mathcal S_{\delta,r}$. It cuts along the central $2$-spheres of $\delta$-necks, glues in standard caps, and discards components of known topology (spherical space forms, $S^2\times S^1$, $\mathbb{RP}^3\#\mathbb{RP}^3$, and the like).
\end{itemize}
The main theorems of the Hamilton--Perelman theory can then be stated as follows.

\begin{theorem}[Hamilton--Perelman, in impulse-control form \cite{perelman2,perelman3,cao-zhu,morgan-tian,kleiner-lott08}]\label{thm:impulse}
For every closed orientable $3$-manifold with normalised initial metric, there are nonincreasing positive functions $\delta(t)$ and $r(t)$ (the feedback gains) such that:
\begin{enumerate}[label=(\roman*)]
\item the closed-loop hybrid system has a trajectory defined for all $t\ge0$. It is not unique in general, since each surgery involves choices;
\item intervention times are discrete, so the impulse control is non-Zeno;
\item each impulse changes the topology only by connected-sum decomposition along $2$-spheres and by discarding components of the types above;
\item if $\pi_1(M)$ is finite, or more generally $M$ is a connected sum of spherical space forms and copies of $S^2\times S^1$, the state reaches the absorbing state $\emptyset$ in finite time.
\end{enumerate}
Consequently, a closed simply connected $3$-manifold is diffeomorphic to $S^3$.
\end{theorem}

The non-uniqueness in (i) disappears in the limit of vanishing surgery scale: Kleiner and Lott \cite{kleiner-lott17} constructed singular Ricci flows as such limits, and Bamler and Kleiner \cite{bamler-kleiner} proved that they are uniquely determined by the initial metric. The canonical flow through singularities is thus the limit of the closed-loop hybrid trajectories as the impulse threshold tends to zero.

The finite-extinction statement (iv) has a Lyapunov-function proof due to Colding and Minicozzi \cite{colding-minicozzi}; Perelman \cite{perelman3} gave a different one. Let $\mathcal W(t)$ be the width of $g(t)$, the min--max area over sweepouts by $2$-spheres representing a nontrivial class in $\pi_3(M)$. Colding and Minicozzi prove that, in the sense of forward difference quotients and across surgeries,
\begin{equation}\label{eq:width}
\frac{\dd}{\dd t}\mathcal W\le-4\pi+\frac3{4(t+C)}\mathcal W,
\end{equation}
with $C$ depending on the initial metric. Since $\frac{\dd}{\dd t}\big(\mathcal W(t+C)^{-3/4}\big)\le-4\pi(t+C)^{-3/4}$, comparison gives
\[
\mathcal W(t)(t+C)^{-3/4}\le\mathcal W(0)C^{-3/4}-16\pi\big((t+C)^{1/4}-C^{1/4}\big),
\]
so $\mathcal W$ would become negative in finite time. Hence the flow must become extinct. In control-theoretic terms, $\mathcal W$ is a finite-time Lyapunov function for the absorbing state $\emptyset$ of the hybrid system, with settling-time bound
\[
T^*\le\Big(C^{1/4}+\frac{\mathcal W(0)C^{-3/4}}{16\pi}\Big)^4-C.
\]

\begin{remark}[A stochastic Lyapunov inequality]\label{rem:stoch-lyap}
For the homothetic stochastic flow, $\mathcal W(g_t)=e^{\xi_t}\mathcal W(\tilde g(\theta_t))$, because area scales linearly with the metric in dimension two. By \eqref{eq:width} and $\dd\theta_t=e^{-\xi_t}\dd t$, $\mathcal W(g_t)$ satisfies, formally and in Stratonovich form,
\[
\dd\mathcal W(g_t)\le\mathcal W(g_t)\circ\dd\xi_t+\Big(-4\pi+\frac{3\,\mathcal W(\tilde g(\theta_t))}{4(\theta_t+C)}\Big)\dd t.
\]
Unlike the explicit time change, this differential inequality makes sense for any noise that acts compatibly with surgery, and it is therefore the form that should generalise to non-homothetic noise, in the spirit of Khasminskii's stochastic Lyapunov functions \cite{khasminskii}.
\end{remark}

\section{Nonlinear filtering of geometric flows, open problems and concluding remarks}\label{sec:filter}

\subsection{The filtering framework}
Let the signal $S_t$ be a Markov process with Feller transition semigroup $(P_t)$ on a Polish space $\mathsf E$, and let the observation be $\dd Y_t=h(S_t)\dd t+\dd\widetilde W_t$ in $\R^m$, with $h$ bounded and continuous and $\widetilde W$ a Brownian motion independent of $S$. Under the reference measure $\widetilde\Pb$ of the Kallianpur--Striebel formula, $Y$ is a Brownian motion independent of $S$, and the unnormalised conditional law
\[
\rho_t(\phi)=\widetilde\E\Big[\phi(S_t)\exp\Big(\int_0^th(S_s)\cdot\dd Y_s-\frac12\int_0^t|h(S_s)|^2\dd s\Big)\,\Big|\,\mathcal F^Y_t\Big]
\]
satisfies the Zakai equation, which in mild (semigroup) form reads
\begin{equation}\label{eq:zakai}
\rho_t(\phi)=\rho_0(P_t\phi)+\int_0^t\rho_s\big(hP_{t-s}\phi\big)\cdot\dd Y_s,\qquad\phi\in C_b(\mathsf E).
\end{equation}
The normalised filter is $\pi_t=\rho_t/\rho_t(1)$. Uniqueness of measure-valued solutions of \eqref{eq:zakai} for Feller signals goes back to Szpirglas \cite{szpirglas}; see \cite{bain-crisan}. For signals given by well-posed martingale problems, the filtered martingale problem of Kurtz and Ocone \cite{kurtz-ocone} applies. This duality route was used for stochastic Navier--Stokes, spin-system and wave signals in \cite{sritharan96,fernando-sritharan,sritharan-mudaliar23,sritharan-mudaliar25}, and its only signal-side input is the Feller property.

\begin{theorem}[Filtering stochastic curve shortening]\label{thm:csf-filter}
Let the signal be the solution $u$ of \eqref{eq:scsf} with $\alpha=0$ and mean-zero noise on $\mathsf E=\dot L^2(\T)$, with initial law $\mu$, and let $h:\dot L^2(\T)\to\R^m$ be bounded and Lipschitz. Then the Kallianpur--Striebel formula defines a solution $\rho^\mu$ of \eqref{eq:zakai}. It is unique in the class of $(\mathcal F^Y_t)$-adapted, weakly continuous processes with values in the finite measures that satisfy $\sup_{t\le T}\widetilde\E\rho_t(1)^2<\infty$, and $\pi^\mu_t$ is the conditional law of $u_t$ given $\mathcal F^Y_t$. Moreover, for every bounded Lipschitz $\phi$ and all initial laws $\mu,\nu$ with finite first moment,
\[
\widetilde\E\big|\rho^\mu_t(\phi)-\rho^\nu_t(\phi)\big|\le\Big(\Lip(\phi)+2\sqrt{2t}\,\norm\phi_\infty e^{\norm h_\infty^2t/2}\big(1+t\norm h_\infty^2\big)^{1/2}\Lip(h)\Big)\mathcal W_1(\mu,\nu).
\]
In particular $\pi^{\mu_k}_t(\phi)\to\pi^\mu_t(\phi)$ in probability whenever $\mathcal W_1(\mu_k,\mu)\to0$.
\end{theorem}

\begin{proof}
By Proposition~\ref{prop:feller}, $(P_t)$ is Feller. Let $\Lambda_t$ be the exponential in the Kallianpur--Striebel formula, so that $\Lambda_t=1+\int_0^t\Lambda_sh(u_s)\cdot\dd Y_s$ and $\widetilde\E\Lambda_t^2\le e^{\norm h_\infty^2t}$. Multiply by $\phi(u_t)$ and condition on $\mathcal F^Y_t$. Under $\widetilde\Pb$ the signal is independent of $Y$, so the Markov property replaces $\phi(u_t)$ by $P_{t-s}\phi(u_s)$ inside the stochastic integral, and \eqref{eq:zakai} follows. The solution lies in the stated class by the bound on $\widetilde\E\Lambda_t^2$.

For uniqueness, let $\delta_t$ be the difference of two solutions with the same initial law. It is a signed measure with $\delta_t(\phi)=\int_0^t\delta_s(hP_{t-s}\phi)\cdot\dd Y_s$ for $\phi\in C_b(\mathsf E)$. Let $M_0$ be a constant with $\widetilde\E|\delta_t(\phi)|^2\le M_0\norm\phi_\infty^2$ for all $t\le T$ and $\phi\in C_b(\mathsf E)$. By the Itô isometry,
\[
\widetilde\E|\delta_t(\phi)|^2=\sum_{i=1}^m\int_0^t\widetilde\E|\delta_s(h_iP_{t-s}\phi)|^2\dd s,
\]
and $\norm{h_iP_{t-s}\phi}_\infty\le\norm h_\infty\norm\phi_\infty$ by the Feller property and contractivity of $P_{t-s}$. By induction $\widetilde\E|\delta_t(\phi)|^2\le M_0\norm\phi_\infty^2(m\norm h_\infty^2t)^j/j!$ for every $j$, so $\delta_t(\phi)=0$. A countable family of functions in $C_b(\mathsf E)$ separates finite measures, so $\delta_t=0$ almost surely for each $t$, and for all $t$ by continuity. The argument uses only that $\mathsf E$ is Polish, that the signal is Feller and that $h$ is bounded and continuous.

For the stability estimate, let $u^x$ denote the solution started at $x$ and $\Lambda^x_t=\exp(a^x_t)$ with $a^x_t=\int_0^th(u^x_s)\cdot\dd Y_s-\frac12\int_0^t|h(u^x_s)|^2\dd s$. Since $\rho^\mu_t(\phi)=\int\mu(\dd x)\,\widetilde\E[\phi(u^x_t)\Lambda^x_t\mid\mathcal F^Y_t]$ is linear in $\mu$, for a coupling $\varpi$ of $(\mu,\nu)$
\[
\widetilde\E|\rho^\mu_t(\phi)-\rho^\nu_t(\phi)|\le\iint\varpi(\dd x,\dd z)\Big(\widetilde\E\big[|\phi(u^x_t)-\phi(u^z_t)|\Lambda^x_t\big]+\norm\phi_\infty\widetilde\E|\Lambda^x_t-\Lambda^z_t|\Big),
\]
where $u^x$ and $u^z$ are driven by the same noise. Under $\widetilde\Pb$ the signal is independent of $Y$, so $\widetilde\E[\Lambda^x_t\mid u^x,u^z]=1$, and by Theorem~\ref{thm:csf-path} the first term is at most $\Lip(\phi)\norm{x-z}$. For the second, $|e^a-e^b|\le|a-b|(e^a+e^b)$ and the Cauchy--Schwarz inequality give $\widetilde\E|\Lambda^x_t-\Lambda^z_t|\le(\widetilde\E|a^x_t-a^z_t|^2)^{1/2}(\widetilde\E(\Lambda^x_t+\Lambda^z_t)^2)^{1/2}$. Here $\widetilde\E(\Lambda^x_t)^2\le e^{\norm h_\infty^2t}$, so the second factor is at most $2e^{\norm h_\infty^2t/2}$, and by the Itô isometry (with $Y$ independent of the signal) and the pathwise contraction,
\[
\begin{aligned}
\widetilde\E|a^x_t-a^z_t|^2&\le2\int_0^t\widetilde\E|h(u^x_s)-h(u^z_s)|^2\dd s+\frac t2\int_0^t\widetilde\E\big(|h(u^x_s)|^2-|h(u^z_s)|^2\big)^2\dd s\\
&\le2t\big(1+t\norm h_\infty^2\big)\Lip(h)^2\norm{x-z}^2.
\end{aligned}
\]
Combining, and choosing $\varpi$ optimal for $\mathcal W_1$, gives the estimate. Since $\rho_t(1)>0$ almost surely, the convergence of $\pi_t$ in probability follows.
\end{proof}

A detailed derivation of the Zakai equation for this model by backward Kolmogorov duality follows the route of \cite{sritharan96,sritharan-mudaliar23,sritharan-mudaliar25} and is not reproduced here. Stability of the filter, meaning forgetting of the initial condition at a rate as $t\to\infty$, is open for the reasons explained in \S\ref{sec:csf-long}: the estimate of Theorem~\ref{thm:csf-filter} grows in $t$, and only polynomial stability of the signal is known.

\subsection{Filtering the geometry of a stochastic Ricci flow}\label{sec:ricci-filter}
The reduction of Theorem~\ref{thm:homothetic} turns the geometric estimation problem for \eqref{eq:hrf} into a filtering problem for a two-dimensional hypoelliptic diffusion. The signal is $S_t=(\xi_t,\theta_t)$ with
\begin{equation}\label{eq:signal}
\dd\xi_t=\sigma\dd\beta_t+\mu\dd t,\qquad\dd\theta_t=e^{-\xi_t}\dd t,
\end{equation}
and the metric $g_t=e^{\xi_t}\tilde g(\theta_t)$ is a known function of $S_t$ once the deterministic flow $\tilde g$ has been computed. The initial state $(\xi_0,\theta_0)$ may be random, describing uncertainty about the initial scale and the ``age'' of the geometry. A natural observation is a saturated volume measurement: since $\Vol(e^\xi\tilde g)=e^{n\xi/2}\Vol(\tilde g)$,
\[
\dd Y_t=h(S_t)\dd t+\dd\widetilde W_t,\qquad h(\xi,\theta)=\Psi\Big(\frac n2\xi+\log\Vol\tilde g(\theta)\Big)=\Psi\big(\log\Vol(g_t)\big),
\]
with $\Psi\in C_b^\infty(\R)$. When $\tilde g$ is a smooth Ricci flow on $[0,T^*)$ (for instance, the round sphere), this $h$ is smooth on $\R\times[0,T^*)$, and we extend it smoothly to $\theta\ge T^*$. For a flow with surgery, $\theta\mapsto\Vol\tilde g(\theta)$ jumps at the surgery times, so this $h$ is only piecewise smooth; part (c) below does not involve $h$, but parts (a) and (b), as stated, then require a smooth observation function.

\begin{theorem}[Zakai filter for the homothetic stochastic Ricci flow]\label{thm:ricci-filter}
Let $h\in C_b^\infty(\R\times[0,\infty))$.
\begin{enumerate}[label=(\alph*)]
\item The martingale problem for $\mathcal A=\frac{\sigma^2}2\pd_\xi^2+\mu\pd_\xi+e^{-\xi}\pd_\theta$ is well posed. The Zakai equation
\[
\rho_t(\phi)=\rho_0(\phi)+\int_0^t\rho_s(\mathcal A\phi)\dd s+\int_0^t\rho_s(h\phi)\dd Y_s,\qquad\phi\in C_c^\infty(\R^2),
\]
has a unique finite-measure-valued solution, and $\pi_t=\rho_t/\rho_t(1)$ is the conditional law of $(\xi_t,\theta_t)$.
\item The vector fields $X_1=\sigma\pd_\xi$ and $X_0=\mu\pd_\xi+e^{-\xi}\pd_\theta$ satisfy the parabolic Hörmander condition everywhere, since $[X_1,X_0]=-\sigma e^{-\xi}\pd_\theta$. If $\rho_t$ has a smooth density $p_t$, then $p_t$ solves the degenerate stochastic PDE
\[
\dd p=\Big(\frac{\sigma^2}2\pd_\xi^2p-\mu\pd_\xi p-e^{-\xi}\pd_\theta p\Big)\dd t+hp\dd Y_t.
\]
\item For $\mu>0$ and $\nu=2\mu/\sigma^2$, the conditional probability that the stochastic geometry ever becomes extinct is $\Pb(\zeta<\infty\mid\mathcal F^Y_t)=\pi_t(q)$, where
\[
q(\xi,\theta)=\begin{cases}1,&\theta\ge T^*,\\[2pt]\dfrac{\gamma\big(\nu,2e^{-\xi}/(\sigma^2(T^*-\theta))\big)}{\Gamma(\nu)},&\theta<T^*.\end{cases}
\]
\end{enumerate}
\end{theorem}

\begin{proof}
(a) The coefficients of \eqref{eq:signal} are locally Lipschitz, and solutions do not explode, because $\xi$ is a Brownian motion with drift and $\theta$ is the integral of a continuous function. Hence strong existence and pathwise uniqueness hold, and so does well-posedness of the martingale problem \cite{stroock-varadhan}. Existence and uniqueness for the Zakai equation then follow from the filtered martingale problem \cite{kurtz-ocone}, \cite[Chs.~3--4]{bain-crisan}, since $h$ is bounded.

(b) The bracket is a direct computation, and $\{X_1,[X_1,X_0]\}$ spans $\R^2$ at every point. The equation for $p$ is the formal adjoint of (a). Note that $e^{-\xi}$ does not depend on $\theta$. Under Hörmander's condition, smoothness of the conditional density is established by the partial Malliavin calculus of Kusuoka and Stroock \cite{kusuoka-stroock}; applying their results here requires a localisation, because $e^{-\xi}$ is unbounded. We do not carry this out, and for that reason part (b) assumes that a smooth density exists.

(c) By the Markov property,
\[
\int_t^\infty e^{-\xi_s}\dd s=e^{-\xi_t}\int_0^\infty e^{-(\xi_{t+u}-\xi_t)}\dd u=e^{-\xi_t}\theta'_\infty,
\]
where $\theta'_\infty\overset d=2/(\sigma^2Z_\nu)$ (Theorem~\ref{thm:extinct}(b)) is independent of $\mathcal F_t\vee\mathcal F^Y_t$, because the future increments of $\beta$ are. Extinction occurs if and only if $\theta_t\ge T^*$ or $e^{-\xi_t}\theta'_\infty>T^*-\theta_t$, up to a null set. Conditioning on $S_t$ gives $q(S_t)$, and the tower property gives $\pi_t(q)$.
\end{proof}

\begin{remark}\label{rem:ricci-filter}
Theorem~\ref{thm:ricci-filter} is the geometric analogue of the Kalman filter for the harmonic modes in Theorem~\ref{thm:hodge}. Again only the neutral directions, here scale and clock, are uncertain, and the deterministic flow is known. It provides a Bayesian forecast of the collapse of a randomly inflating geometry from noisy volume data.
\end{remark}

\subsection{Open problems}\label{sec:open}
We close with problems that the analysis above makes precise.

\begin{problem}[Ergodic control and filter stability for curve shortening]\label{op:ergodic}
For \eqref{eq:scsf} with nondegenerate mean-zero additive noise, the semigroup is $\mathcal W_2$-non-expansive (Proposition~\ref{prop:feller}) but is known to be polynomially stable \cite{es-sarhir-vrs}. Does the ergodic HJB equation $\lambda=\inf_a\{\mathcal L^aV+\ell+\frac12|a|^2\}$ have a solution $(\lambda,V)$ with $V$ Lipschitz on $\dot L^2$? Is the filter of Theorem~\ref{thm:csf-filter} stable at a polynomial rate? The vanishing-discount and coupling methods usually require uniform or exponential mixing, which is not available here.
\end{problem}

\begin{problem}[Stochastic Ricci flow with spatially inhomogeneous noise]\label{op:inhom}
Construct solutions of $\dd g=-2\Ric(g)\dd t+\sum_kg\,e_k\circ\dd\beta_k$, with conformal noise modulated by functions $e_k$ on $M$, in dimension $3$. Here the noise no longer commutes with $\Ric$, and terms involving $\nabla e_k$ and $\Delta e_k$ enter the drift. On surfaces, Proposition~\ref{prop:surf} suggests treating the equation as a stochastic logarithmic fast-diffusion equation in $\dot H^{-1}$; the difficulty is positivity of $v$.
\end{problem}

\begin{problem}[Noise versus surgery]\label{op:surgery}
For the noisy flows of the previous problem, perform surgery with deterministic parameters $\delta(t)$ and $r(t)$. Do canonical neighbourhoods persist with high probability under small noise? Is the number of surgeries on finite intervals almost surely finite? A large deviation principle for the first surgery time, in the spirit of Theorem~\ref{thm:ldp-ext}, would quantify noise-induced premature singularities.
\end{problem}

\begin{problem}[Curvature-invariance feedback]\label{op:invariance}
In the spirit of the flow-invariance feedback of Barbu and Sritharan \cite{barbu-sritharan01}, characterise the initial metrics $g_0$ and control bounds $\rho$ for which there is a feedback $\alpha=\alpha(g)$ with $\norm\alpha\le\rho$ keeping $\{|\Rm|\le\Lambda\}$ invariant under \eqref{eq:crdt}. The Nagumo tangency condition requires that the derivative of $|\Rm|^2$ along $-2\Ric+\alpha$ be nonpositive on $\{|\Rm|=\Lambda\}$. Hamilton's evolution equation $\pd_t\Rm=\Delta\Rm+Q(\Rm)$ shows that the quadratic term $Q$ is what must be compensated. For simply connected $M^3$, Theorem~\ref{thm:impulse} shows that without control the answer is negative; the question is the minimal control effort.
\end{problem}

\begin{problem}[Fano manifolds and negative discount]\label{op:fano}
For $c_1(X)>0$ the Kähler--Einstein equation becomes a Bellman equation with negative discount (Remark~\ref{rem:fano}). The notion of K-stability is due to Tian \cite{tian97} and Donaldson \cite{donaldson02}, and Chen, Donaldson and Sun \cite{cds} proved that K-polystability implies the existence of a Kähler--Einstein metric. Interpret the Futaki invariant and K-stability as obstructions to the existence of an optimal stationary control. Is there a stochastic game formulation, with two players and opposite discounts, whose value exists precisely in the K-polystable case?
\end{problem}

\begin{problem}[Stochastic harmonic map flow from surfaces]\label{op:hm}
For $\dim M=2$, $K_N\le0$ and noise given by Killing fields of $N$, prove global existence and a large deviation principle for the stochastic harmonic map flow. Determine whether energy-critical noise can produce bubbling despite $K_N\le0$; compare \cite{hocquet} for spherical targets.
\end{problem}

\begin{problem}[Filtering from curvature observations]\label{op:curv}
Develop the Zakai theory for observations of the scalar curvature, $\dd Y=\big(\int_MR(g_t)\phi\dd V_{g_t}\big)\dd t+\dd\widetilde W$, of a stochastic Ricci flow with inhomogeneous noise. Here the signal is genuinely infinite-dimensional, and the duality method of \cite{sritharan-mudaliar23,sritharan-mudaliar25} would need a Feller property for the stochastic Ricci--DeTurck flow.
\end{problem}

\subsection{Concluding remarks}
The geometric flows studied here were invented to prove existence theorems: for harmonic maps, Hermitian--Einstein metrics, Kähler--Einstein and Calabi--Yau metrics, and canonical geometric decompositions of $3$-manifolds. They also carry structures on which control and stochastic analysis can be built: a contraction in a suitable metric, a convex potential, or an invariance that decouples a scalar direction. Some of the objects involved are themselves value functions: the Kähler potential under Cao's flow, the Calabi--Yau and Kähler--Einstein potentials, and Perelman's reduced length. This extends a correspondence between geometric evolution and dynamic programming that includes the level-set treatment of mean curvature flow, the stochastic target representation of the Ricci flow on surfaces, and the Gaveau--Krylov representation of Monge--Ampère equations.

\section*{Use of Generative-AI tools declaration}
Claude (Anthropic) was used, under the author's direction, to search the literature, to draft, check and revise statements and proofs, and to prepare the text and the \LaTeX{} source. The author takes full responsibility for the content.

\section*{Data availability}
No data were generated or analysed in this study.

\section*{Conflict of interest}
The author declares that there are no conflicts of interest.

\end{document}